\documentclass[12pt]{amsart}

\usepackage{mathrsfs}
\usepackage{amsfonts}
\usepackage{amssymb}
\usepackage{amsfonts, amscd, amsmath, mathrsfs, amssymb, amsthm, amsxtra, bbding, epsfig, graphicx, latexsym, url}
\usepackage[papersize={8.3in,11.8in},textwidth=16.8cm,textheight=23.2cm,centering]{geometry}
\usepackage{enumerate}
\usepackage{caption} 

\usepackage{graphicx}
\usepackage{tikz}
\usepackage{float}

\usepackage{xcolor}
\definecolor{cite}{rgb}{0.00,0.60,1.00}
\definecolor{url}{rgb}{1.00,0.10,0.80}
\definecolor{link}{rgb}{0.00,0.00,1.00}
\usepackage[colorlinks,linkcolor=link,urlcolor=url,citecolor=cite,pagebackref,breaklinks]{hyperref}

\hypersetup{
pdfstartpage=1,
pdfstartview=FitH}

\DeclareFontFamily{U}{mathx}{\hyphenchar\font45}
\DeclareFontShape{U}{mathx}{m}{n}{
      <5> <6> <7> <8> <9> <10>
      <10.95> <12> <14.4> <17.28> <20.74> <24.88>
      mathx10
      }{}
\DeclareSymbolFont{mathx}{U}{mathx}{m}{n}
\DeclareMathAccent{\widecheck}{\mathalpha}{mathx}{"71}

\numberwithin{equation}{section}

\allowdisplaybreaks

\newtheorem{theorem}{Theorem}[section]
\newtheorem{lemma}[theorem]{Lemma}

\newtheorem{proposition}[theorem]{Proposition}

\newtheorem{conjecture}[theorem]{Conjecture}

\makeatletter
\newcounter{roem}
\renewcommand{\theroem}{\Roman{roem}}

\newcommand{\c@org@eq}{}
\let\c@org@eq\c@equation
\newcommand{\org@theeq}{}
\let\org@theeq\theequation

\newcommand{\setroem}{
\let\c@equation\c@roem
 \let\theequation\theroem}

\newcommand{\setarab}{
\let\c@equation\c@org@eq
\let\theequation\org@theeq}
\makeatother

\newtheorem*{claim*}{Claim}

\theoremstyle{remark}
\newtheorem{remark}[theorem]{\bf Remark}

\newcommand{\ud}{\mathrm{d}}
\newcommand{\ue}{\mathrm{e}}

\newcommand{\tr}{\mathrm{tr}}
\newcommand{\sym}{\mathrm{sym}}

\newcommand{\kl}{\mathrm{Kl}}
\newcommand{\Frob}{\mathrm{Frob}}

\newcommand{\SL}{\mathrm{SL}}

\usepackage{scalerel}

\DeclareMathOperator{\Mod}{mod}

\DeclareMathOperator{\Sym}{Sym}
\renewcommand{\bmod}[1]{\,(\Mod{ #1})}

\newcommand{\ba}{\mathbf{a}}

\newcommand{\bk}{\mathbf{k}}

\newcommand{\bp}{\mathbf{p}}

\newcommand{\balpha}{\boldsymbol{\alpha}}
\newcommand{\bbeta}{\boldsymbol{\beta}}
\newcommand{\bgamma}{\boldsymbol{\gamma}}

\newcommand{\bF}{\mathbf{F}}

\newcommand{\bQ}{\mathbf{Q}}
\newcommand{\bR}{\mathbf{R}}
\newcommand{\bZ}{\mathbf{Z}}

\newcommand{\cC}{\mathcal{C}}

\newcommand{\cE}{\mathcal{E}}

\newcommand{\cG}{\mathcal{G}}
\newcommand{\cH}{\mathcal{H}}

\newcommand{\cK}{\mathcal{K}}
\newcommand{\cL}{\mathcal{L}}
\newcommand{\cM}{\mathcal{M}}

\newcommand{\cP}{\mathcal{P}}

\newcommand{\cT}{\mathcal{T}}

\newcommand{\fc}{\mathfrak{c}}

\def\le{\leqslant}
\def\leq{\leqslant}
\def\ge{\geqslant}
\def\geq{\geqslant}

\usepackage{graphicx}
\usepackage{tikz}

\begin{document}

\title{Sign changes of Kloosterman sums}

\author{Kaisa Matom\"aki}

\address{Department of Mathematics and Statistics, University of Turku, 20014 Turku, Finland}

\email{ksmato@utu.fi}

\author{Ping Xi}

\address{School of Mathematics and Statistics, Xi'an Jiaotong University, Xi'an 710049, P. R. China}
\email{ping.xi@xjtu.edu.cn}

\date{\today}

\begin{abstract}
	We prove that there exist $\gg X/\log X$ square-free integers $n\in (X,2X]$ such that the Kloosterman sum $\kl(1,n)$ is positive (or respectively negative) and $n$ has at most 3 prime factors. In the proof we use a sieve method to detect products of  at most three primes, and estimate the resulting sums using vertical equidistribution results for Kloosterman sums. 
	
	The main difference compared to previous works on the topic is our different sieve set-up. In particular we use the $\beta$-sieve while all the previous works used  Selberg's sieve. The use of the more combinatorial $\beta$-sieve simplifies the argument and allows us to take more advantage of the equidistribution results. In addition to introducing the new sieve set-up, we also prove and use new equidistribution estimates. 
	
\end{abstract}

\maketitle

\section{Introduction}

For $n\in\bZ^+$ and $a\in\bZ,$ define the normalized Kloosterman sum
\[\kl(a,n)=\frac{1}{\sqrt{n}}~\sideset{}{^*}\sum_{u\bmod n}\ue\Big(\frac{au+\overline{u}}{n}\Big),\]
where $e(t) = \exp(2\pi i t)$ and $u \overline{u} \equiv 1 \pmod{n}$. Replacing $u$ by $-u$ one sees that $\kl(a,n)$ is always real-valued.

We first quickly formulate our main theorem.
\begin{theorem}\label{thm:main}
	For all sufficiently large $X$ and each choice of $\pm,$ we have
	\begin{align*}
		|\{X<n\leqslant 2X: \pm \kl(1,n)>0,~\mu^2(n)=1,~\Omega(n)\leqslant3\}|\gg \frac{X}{\log X},
	\end{align*}
	where $\Omega(n)$ counts the total number of prime factors of $n$ and $\mu$ is the M\"obius function.
\end{theorem}

The celebrated Weil bound~\cite{We48} gives that $|\kl(a,n)|\leqslant \tau(n),$ where $\tau$ is the divisor function. In particular, $|\kl(a,p)|\leqslant2$ for each prime $p$. Katz~\cite{Ka80} has made the following Sato-Tate conjecture concerning their distribution. 
\begin{conjecture}[Katz]\label{conj:KatzST}
	Let $a\neq0$ be a fixed integer. Then the (multi)set $\{\kl(a,p):\text{primes }p\nmid a\}\subseteq[-2,2]$ equidistributes with respect to the Sato--Tate measure $\frac{1}{2\pi}\sqrt{4-t^2}\ud t$.
\end{conjecture}

In particular, Conjecture \ref{conj:KatzST} implies that, as $x \to \infty$, asymptotically half of the primes $p \leq x$ satisfy $\kl(1,p)>0$. Thus Conjecture \ref{conj:KatzST} implies that the constant $3$ in Theorem~\ref{thm:main} can be replaced by $1$.

However, Conjecture \ref{conj:KatzST} remains wide open. In contrast, the corresponding Sato--Tate conjectures for non-CM elliptic curves (over $\bQ$) and non-CM holomorphic cuspidal newforms (over $\bQ$) of weight at least two were settled by Barnet-Lamb, Geraghty, Harris and Taylor~\cite[Section 8]{BGHT11}, building on earlier work~\cite{CHT08,Ta08,HSBT10}.

As a dual case of Conjecture \ref{conj:KatzST},
Katz \cite{Ka88} established the following vertical equidistribution of Kloosterman sums with respect to the Sato--Tate measure.
\begin{proposition}[Katz]\label{prop:KatzST}
	As $p\rightarrow \infty,$ the (multi)set $\{\kl(a,p):a\in\bF_p^\times\}\subseteq[-2,2]$ becomes equidistributed with respect to the Sato--Tate measure $\frac{1}{2\pi}\sqrt{4-t^2}\ud t$.
\end{proposition}

Estimates in the flavour of Theorem \ref{thm:main} were initiated in a pioneering work of Fouvry and Michel \cite{FM07} and the following bounds for the number of prime factors were obtained previously:
\begin{itemize}
	\item 23, Fouvry and Michel \cite{FM07};
	\item 18, Sivak-Fischler \cite{SF09};
	\item 15, Matom\"{a}ki \cite{Ma11};
	\item 10, Xi \cite{Xi15};
	\item 7, Xi \cite{Xi18};
	\item 6, Zhang and Zhong \cite{ZZ24};
	\item 5, Xiao \cite{Xiao26};
	\item 4, Xiao and Li \cite{XL26}.
\end{itemize}

To prove  Theorem~\ref{thm:main} we use a sieve method to detect products of at most 3 primes, and estimate the resulting sums using vertical equidistribution estimates for Kloosterman sums. The main difference to all the previous works is our  sieve set-up. In particular we use the $\beta$-sieve while all the previous works used  Selberg's sieve. The use of the more combinatorial $\beta$-sieve simplifies the argument and allows us to take more advantage of the equidistribution results. In addition to introducing the new sieve set-up, we also prove and use new equidistribution estimates. We will discuss the proof  of Theorem~\ref{thm:main} in more detail in Section~\ref{sec:Outline} --- we discuss the equidistribution results in Section~\ref{ssec:equi-intro} and the sieve set-up in Section~\ref{ssec:sieve}. 

All the numerical bounds in this manuscript were obtained using SageMath. Multidimensional integrals were computed utilizing the \verb|sieve_integral| package\footnote{available at \url{https://github.com/sarydrappeau/sieve\_integral}} due to Drappeau and Mounier~\cite{DM26}. 

When finishing this paper, we learned that Guang Hu, Jinghai Liu and Yu Zhang \cite{HLZ26} are also finishing a paper proving Theorem \ref{thm:main} and that the same result is claimed in an AI-generated manuscript~\cite{Li26}. Our work is independent of and different from both of these works.

\subsection*{Notation and conventions}
Denote by $\mathbb{P}$ the set of primes and by $\Lambda$ the von Mangoldt function. The letter $p$ with or without subscripts denotes a prime number and $\omega(n)$ is the number of distinct prime factors of $n$. 

For a sequence $\balpha=(\alpha_m)$, the $\ell_2$-norm is denoted by $\|\boldsymbol\alpha\|=(\sum_m|\alpha_m|^2)^{1/2}.$ For $M \in \mathbb{R}_+$, we write $m \sim M$ when $m \in (M, 2M]$.

\subsection*{Acknowledgements}
The authors thank Philippe Michel for valuable comments and encouragement. Part of this work was carried out during the FOUVRY-73 programme at the Bernoulli Center at EPFL. The authors thank the Bernoulli Center and the organisers for their hospitality and for providing a stimulating research environment.

K.M. is partially supported by Research Council of Finland grant nos. 370133 and 364214 and she had access to OpenAI models through the ChatGPT for Academic Researchers program. P.X. is supported in part by NSFC (No. 12625101).

\subsection*{AI Declaration} The mathematical ideas and the exposition are due to the authors. Large language models were used for studying the background literature, for performing and optimizing numerical computations, for typesetting handwritten notes, and for proofreading the manuscript. A large language model also helped to formulate the first versions of the proof of Lemma~\ref{lm:bilinearform-twisted-factorization} from the proof idea of the authors.

\section{Outline of the proof} \label{sec:Outline}

As discussed in the introduction, the proof consists of two parts, equidistribution estimates for Kloosterman sums and a sieve set-up.

\subsection{Equidistribution estimates} \label{ssec:equi-intro}
We will need to estimate, for several fixed values of $r \geq 2$, sums of $\kl(1, p_1 \dotsm p_r)$ with $p_j$ running over distinct primes satisfying certain size conditions. In the spirit of Conjecture~\ref{conj:KatzST}, we expect that $\kl(1, p_1 \dotsm p_r)/2^r$ equidistributes with respect to a certain probability measure $\mu^{(r)}$ obtained from the Sato--Tate measure (see Section~\ref{ssec:EquiSet-up} for the precise definition).

 By the Chinese remainder theorem,
\begin{align*}
	\kl(1,p_1 \dotsm p_r)=\kl(\overline{(p_2 \dotsm p_r)^2},p_1)\kl(\overline{p_1^2},p_2 \dotsm p_r),
\end{align*}
where 
\[
\overline{p_2 \dotsm p_r} p_2 \dotsm p_r \equiv 1 \bmod{p_1} \quad \text{and}\quad \overline{p_1} p_1 \equiv 1 \bmod{p_2 \dotsm p_r}.
\]
Note that $\kl(1,p_1 \dotsm p_r)$ is related to the information of Kloosterman sums in the horizontal direction, but the above twisted multiplicativity allows us to utilize facts about vertical Sato--Tate distribution. Thus, while we cannot show that $\kl(1,p_1 \dotsm p_r)/2^r$ is equidistributed with respect to $\mu^{(r)}$ we can, for many ranges of primes, show that $\kl(\overline{(p_2 \dotsm p_r)^2},p_1)/2$ equidistributes with respect to $\mu^{(1)}$ and $\kl(\overline{p_1^2},p_2 \dotsm p_r)/2^{r-1}$ equidistributes with respect to $\mu^{(r-1)}$. Combining these equidistributions via the rearrangement inequality (see Lemma \ref{lm:Matomaki} below) gives us upper and lower bounds for averages of $|\kl(1,p_1 \dotsm p_r)|$.

By Weyl's criterion, proving such equidistribution results boils down to bounding sums of symmetric powers of Kloosterman sums (see Section~\ref{ssec:sympower} for their definition). In particular we need, for all fixed $k, k_i \in \mathbb{Z}_+$ and for as large ranges of $L, M, N$ as possible, power-saving upper bounds for sums of the types 
	\begin{align} \label{eq:symprimes}
	\sum_{\substack{\ell \sim L\\ \ell \in \mathbb{P}, \, \ell \neq p}}\sym_k(\theta_p(h\overline{\ell^2})),
\end{align}

	\begin{align} \label{eq:symtypeII}
		\mathop{\sum_{m\sim M}\sum_{n\sim N}}_{(mn,p)=1}
	\alpha_m\beta_n\sym_k(\theta_p(h\overline{(mn)^2})),
\end{align}

\begin{align}\label{eq:twistedbilinearformIntro}
\mathop{\sum_{m\sim M}\sum_{n\sim N}}_{(mn,p_1\cdots p_s)=1}\alpha_m\beta_n\gamma_{m,n}
	\prod_{1\leqslant i\leqslant s}\sym_{k_i}(\theta_{p_i}(a_i\overline{(mn)^2})),\end{align}
	where $\gamma_{m,n}$ is bounded and periodic in $m \pmod{n}$.
These in turn are special cases of similar sums of general trace functions. 

In Lemmas \ref{lm:linearform-primevariable-primemoduli} and \ref{lm:bilinear-primemoduli} below, we apply the work of Fouvry, Kowalski and Michel~\cite{FKM14} to bound~\eqref{eq:symprimes} and~\eqref{eq:symtypeII}.  When $\beta_n = \Lambda(n)$ in~\eqref{eq:symtypeII}, we obtain in Lemma~\ref{lem:bilinear-primevariables} below a better bilinear estimate by bringing in Heath-Brown's identity and a recent Type I bound due to Fouvry, Kowalski, Michel and Sawin \cite{FKMS25}, who succeeded in bounding general bilinear forms with trace functions ``below the P\'olya--Vinogradov range". 

In Lemma~\ref{lm:bilinearform-twisted-compositemoduli} below, we recall the work of Fouvry and Michel~\cite{FM07} to bound~\eqref{eq:twistedbilinearformIntro}. In Lemma~\ref{lm:bilinearform-twisted-factorization} we prove a similar improved equidistribution result for some ranges ``below the P\'olya--Vinogradov range" when $s \geq 2$ by introducing the $q$-analogue of van der Corput's method developed by Wu and Xi \cite{WX21}.

\subsection{The sieve set-up} \label{ssec:sieve}
Let $R$ be a sufficiently large fixed integer, and put
\[
\delta=2^{-R},\qquad w=X^\delta,\qquad z=X^\gamma,
\qquad \gamma=\frac{2}{15},\qquad
\theta=\frac12-2\sqrt\delta.
\]
Let $\psi \colon \bR \to \bR_{\geq 0}$ be a smooth function, supported in $[1,2]$, with
$\widehat\psi(0)=\int\psi(t)\ud t \gg 1$, and write
\[
\mathcal M_X=\widehat\psi(0)\frac{X}{\log X}.
\]
Write $P(w,z)=\prod_{w\leq p<z}p$ and $P(z)=P(2,z)$.
Define
\[
H^\pm(X)=\sum_n\psi\!\left(\frac nX\right)\mu^2(n)
(|\mathrm{Kl}(1,n)|\pm\mathrm{Kl}(1,n))W(n)
\]
with
\[
W(n)=\mathbf1_{(n,P(z))=1}\mathbf1_{\Omega(n)\leq3}.
\]
Let
\[
\widetilde W_1(n)=\sum_{d\mid(n,P(w,z))}\lambda_d^+,
\qquad
\widetilde W_2(n)=\sum_{e\mid(n,P(w))}\rho_e^+,
\]
where $\lambda_d^+$ are upper bound linear sieve coefficients (i.e. $\beta$-sieve with $\beta = 2$)\footnote{Actually the ``dimension" of the original problem is $<1$ and it would be numerically better to choose somewhat smaller $\beta$. However, using the linear sieve simplifies the argument, and as it is sufficient for our purposes, we use it.} of level $X^\theta$, and $\rho_e^+$ are upper bound $\beta$-sieve coefficients with $\beta = \beta_0 := 100$ and of level $X^{\sqrt\delta}$.  A trivial observation is that
\[
\widetilde W_1(n) \widetilde W_2(n)\geqslant \mathbf1_{(n,P(z))=1}\geqslant W(n).
\]

According to Fouvry and Michel \cite[Proposition 2.1]{FM07} (see~\cite[Corollaire 2.2]{SF09} for a deduction of a version with square-free support), we have
\begin{align*}
	\sum_n\psi\!\left(\frac nX\right)\mu^2(n)
	\mathrm{Kl}(1,n)\widetilde W_1(n)\widetilde W_2(n)\ll_\delta X(\log X)^{-2}.
\end{align*}
Hence
\begin{equation}\label{eq:Hsigmas78}
	H^\pm(X)=H_1(X)\pm H_2(X)+O_\delta(X(\log X)^{-2}),
\end{equation}
where
\begin{align} 
	\label{eq:H1H2def}
	\begin{aligned}
	H_1(X)&=\sum_n\psi\!\left(\frac nX\right)\mu^2(n)
	|\mathrm{Kl}(1,n)|W(n),\\
	H_2(X)&=\sum_n\psi\!\left(\frac nX\right)\mu^2(n)
	\mathrm{Kl}(1,n)(W(n)-\widetilde W_1(n)\widetilde W_2(n)).
\end{aligned}
\end{align}

The proof of Theorem \ref{thm:main} then follows from the following lower bound for $H_1(X)$ and upper bound for $|H_2(X)|.$

\begin{proposition}\label{prop:H1(X)-lowerbound}
	For all sufficiently large $X,$ we have
		\begin{align*}
		H_1(X)>0.3603 \cM_X.
	\end{align*}
\end{proposition}

\begin{proposition}\label{prop:H2(X)-upperbound}
	For all sufficiently large $X,$ we have
		\begin{align*}
		|H_2(X)|<0.3265 \cM_X.
	\end{align*}
\end{proposition}

We shall quickly prove Proposition \ref{prop:H1(X)-lowerbound} in Section~\ref{sec:H1low}
by restricting $n$ to a product of two or three primes of suitable sizes and using vertical equidistribution estimates.

Proposition \ref{prop:H2(X)-upperbound} requires more effort and will be proven in Section~\ref{sec:H2up}. We first show that, with
\[
E_1(n)=\widetilde W_1(n)-\mathbf1_{(n,P(w,z))=1},\qquad
E_2(n)=\widetilde W_2(n)-\mathbf1_{(n,P(w))=1},
\]
we have
\begin{align} \label{eq:H2jdef} 
	\begin{aligned}
	|H_2(X)|
	&\leq \sum_n \psi\!\left(\frac{n}{X}\right)\mu^2(n)|\mathrm{Kl}(1,n)|
	\Bigg[\mathbf 1_{(n,P(z))=1}\mathbf 1_{\Omega(n)>3} +\mathbf1_{(n,P(w))=1}E_1(n) + \tau(n) E_2(n)  \Bigg] \\
	&=:H_{2,1}(X)+H_{2,2}(X)+H_{2, 3}(X),
\end{aligned}
\end{align}
and then bound each $H_{2, j}(X)$.

In bounding $H_{2, 1}(X)$ we first observe that, since $z = X^{2/15}$, only $n$ with $\Omega(n) \in \{4, 5, 6, 7\}$ give non-trivial contributions. We split the sum according to $\Omega(n)$ and bound it using the equidistribution results.

To bound $H_{2, 2}(X)$, we use that, by the definition of linear sieve coefficients
\[
\mathbf1_{(n,P(w))=1}E_1(n) = \sum_{r \text{ odd}} \sum_{\substack{n = p_1 \dotsm p_r \ell \\ w \leq p_r < p_{r-1} < \dotsc < p_1 < z \\  p_1 \dotsm p_m p_m^{2} < X^\theta \text{ for all odd $m < r$} \\ p_1 p_2 \dotsm p_r p_r^{2} \geq X^\theta}} \mathbf{1}_{(\ell, P(p_r)) = 1}
\]
and use again equidistributions. For the part of the sum $H_{2, 2}(X)$, where $\Omega(n) \leq 7$, we give careful upper bounds. When $\Omega(n) \geq 8$, we use a rougher uniform bound which allows us to bound this tail contribution in terms of the upper bound linear sieve function and Buchstab's function. 

The contribution of $H_{2, 3}(X)$ will be shown to be negligible in the spirit of the fundamental lemma of the sieve. In this part we do not need equidistribution estimates, just using Weil's bound suffices. We introduced $\widetilde{W}_2(n)$ exactly for this reason --- we now need equidistribution estimates only when $n$ has a fixed number of prime factors.

\section{Preliminary results}
\subsection{The $\beta$-sieve}
We recall some basic facts about the $\beta$-sieve. More details can be found in \cite[Chapter 11]{FI10}. For $D \geq 2$ and $\beta \geq 1$, define
\[
\mathcal{D} := \{d = p_1 \dotsm p_r \colon p_1 > p_2 > \dotsc > p_r, p_1 \dotsm p_m p_m^{\beta} < D \text{ for all odd $m \leq r$} \}.
\]
Then the upper bound $\beta$-sieve weights of level $D$ are defined via $\lambda_d = \mu(d) \mathbf{1}_{d \in \mathcal{D}}$ and satisfy, for any $z_2 \geq z_1 \geq 1,$
\begin{equation} \label{eq:betasievrem}
\mathbf{1}_{(n, P(z_1, z_2)) = 1} = \sum_{d \mid (n, P(z_1, z_2))} \lambda_d - \sum_{r \text{ odd}} S_r(n),
\end{equation}
where
\[
S_r(n) := \sum_{\substack{n = p_1 \dotsm p_r \ell \\ z_1 \leq p_r < p_{r-1} < \dotsc < p_1 < z_2 \\  p_1 \dotsm p_m p_m^{\beta} < D \text{ for all odd $m < r$} \\ p_1 p_2 \dotsm p_r p_r^{\beta} \geq D}} \mathbf{1}_{(\ell, P(z_1, p_r)) = 1}.
\]

\subsection{Sums over primes}
We will frequently use that, for any $\eta > 0$, integer $h \geq 2$ and any ``nice" region $A \subseteq \{(\kappa_1, \dotsc, \kappa_{h-1}) \in [\eta,1]^{h-1} \colon \kappa_1 + \dotsc +\kappa_{h-1} \leq 1-\eta\}$ we have, by the prime number theorem
\begin{align} \label{eq:primesum->Jh} \begin{aligned}
	\sum_{\substack{p_1, \dotsc, p_h \\ (\frac{\log p_1}{\log X}, \dotsc, \frac{\log p_{h-1}}{\log X}) \in A}} \psi\!\left(\frac{p_1 \dotsm p_h}{X}\right) \mu^2(p_1 \dotsm p_h) = (J_h(A)+o(1))\mathcal{M}_X,
	\end{aligned}
\end{align}
where
\[
J_h(A):=\int_A\frac{d\kappa_1\cdots d\kappa_{h-1}}
{\kappa_1\cdots \kappa_{h-1}(1-\kappa_1-\cdots-\kappa_{h-1})}.
\]

\subsection{Symmetric powers}
\label{ssec:sympower}
Thanks to Weil's bound, there exists a unique $\theta_p(a)\in[0,\pi]$ such that 
\[\kl(a,p)=2\cos\theta_p(a).\]
The equidistribution of $\kl(a,p)$ can be reformulated and guaranteed in terms of $\theta_p(a)$ and the symmetric power $\sym_k(\theta)$ defined, for $k=0$, by $\sym_0(\theta) = 1$ and, for $k \in \bZ_+$, by 
\begin{align*}
	\sym_k(\theta)=
	\begin{cases}
		k+1 & \text{if $\theta = 0$,} \\
		\dfrac{\sin((k+1)\theta)}{\sin\theta} & \text{if $\theta \in (0, \pi)$,} \\
		(-1)^k (k+1) & \text{if $\theta = \pi$.} 
\end{cases}
\end{align*}
Indeed, by the Sato–Tate version of Weyl’s equidistribution criterion (see e.g. \cite[Lemma 3]{Ni91} or \cite[Lemma 3.2]{FLLX25}), we have the following lemma.

\begin{lemma} \label{le:WeylCrit}
Assume that a (multi)set $\mathcal{A} \subseteq \bF_p^\times$ satisfies, for every fixed $k\in\bZ^+,$
	\[
	\sum_{a\in\mathcal{A}}\sym_k(\theta_p(a)) = o(|\mathcal{A}|).
	\]
	Then,  as $p\rightarrow \infty,$ the (multi)set $\{\kl(a,p):a\in \mathcal{A} \}$ becomes equidistributed with respect to the Sato--Tate measure $\frac{1}{2\pi}\sqrt{4-t^2}\ud t.$
\end{lemma} 

In the language of $\ell$-adic cohomology, the Kloosterman sum $\kl(\cdot,p)$ is the trace function  (restricted to $\mathbf{G}_{m}(\bF_p)=\bF_p^\times$) of a suitably normalized geometrically irreducible $\ell$-adic Kloosterman sheaf $\cK\ell$ of rank 2 and pure of weight 0 (see \cite[Theorem 4.1.1]{Ka88}). 

This means $\kl(a,p)=\tr(\Frob_a,\cK\ell)$ and 
\begin{align*}
	\sym_k(\theta_p(a))=\tr(\Frob_a,\Sym^k\cK\ell),
	\end{align*}
where $\Sym^k\cK\ell$ is the $k$-th symmetric power
of the Kloosterman sheaf $\cK\ell$. 

\section{Sums of symmetric powers} \label{sec:EquiSym}

\subsection{Symmetric powers with prime modulus}
By the discussion in Section~\ref{ssec:sympower} the proof of Katz's equidistribution
theorem reduces to the study of
\begin{align*}\sum_{a\in\bF_p^\times}\sym_k(\theta_p(a))=\sum_{a\in\bF_p^\times}\tr(\Frob_a,\Sym^k\cK\ell).\end{align*}
It was proven by Katz \cite[Example 13.6]{Ka88} that
\begin{align*}
	\Big|\sum_{a\in\bF_p^\times}\sym_k(\theta_p(a))\Big|\leqslant \frac{k+1}{2}\sqrt{p},
\end{align*}
which by Lemma~\ref{le:WeylCrit} implies Proposition \ref{prop:KatzST}.

The equidistribution illustrated by Proposition \ref{prop:KatzST} is over the whole $\bF_p^\times,$ and a similar phenomenon is expected to be valid over sparse subsets.
In particular, Michel \cite{Mi95} proved that the equidistribution is still valid if $\bF_p^\times$ is replaced by any interval longer than $p^{1/2+\varepsilon}$ with $\varepsilon>0.$ 
In fact, as noted immediately after \cite[Corollaire 2.9]{Mi95}, for every $k \geq 1$, one has
\begin{align} \label{eq:Mi95}
	\sum_{a\in I}\sym_k(\theta_p(a))\ll_k p^{\frac{1}{2}}\log p
\end{align}
for any interval $I$ in $\bF_p^\times.$ This in turn follows, by the P\'olya--Vinogradov completion method, from a bound for the sum
\begin{align*}
	\sum_{a\in\bF_p^\times}\sym_k(\theta_p(a))\psi(a)=\sum_{a\in\bF_p^\times}\tr(\Frob_a,\Sym^k\cK\ell\otimes \cL_\psi),\end{align*}
where $\psi$ is an additive character of $\bF_p$ and $\cL_\psi$ is the corresponding Artin--Schreier sheaf.

As described in Section~\ref{ssec:equi-intro}, to prove Theorem \ref{thm:main}, we require results concerning vertical equidistribution of Kloosterman sums in different aspects. These are mostly special cases of results for sums of trace functions.

We first state a result concerning a sum over primes~\eqref{eq:symprimes}. This is a special case of the work of Fouvry, Kowalski and Michel \cite[Theorem 1.5]{FKM14}, taking there
\begin{equation} \label{eq:Klchoice}
K(q)=\sym_k(\theta_p(h\overline{q}^2)) = \tr(\Frob_{h\overline{q}^2},\Sym^k\cK\ell)
= \tr\!\left(\Frob_q,
[x\mapsto h/x^2]^*\Sym^k\cK\ell\right).
\end{equation}

\begin{lemma}\label{lm:linearform-primevariable-primemoduli}
	Let $\varepsilon \in (0, 1/4)$ and  $k\in\bZ^+$. Let $p$ be a large prime, $L\geq p^{\frac{3}{4}+\varepsilon},$ and $(h,p)=1.$ Then
	\begin{align*}
		\sum_{\substack{\ell\leqslant L\\ \ell\neq p\text{ prime}}}\sym_k(\theta_p(h\overline{\ell^2}))\ll Lp^{-\varepsilon/20},
	\end{align*}
	where the implied constant depends only on $\varepsilon$ and (polynomially on) $k$.
\end{lemma}
 
We next state estimates for bilinear sums with symmetric powers of Kloosterman sums.
The following lemma, giving a P\'olya--Vinogradov type estimate, follows from the work of Fouvry, Kowalski, and Michel~\cite[Theorem 1.17 (1)]{FKM14}.

\begin{lemma}\label{lm:bilinear-primemoduli}
Let $\varepsilon \in (0, 1/4)$ and  $k\in\bZ^+$. Let $p$ be a large prime, $(h,p)=1,$ and 
\[
M\geq p^\varepsilon \quad \text{and} \quad N\geq p^{\frac{1}{2}+\varepsilon}.
\]
Then, for any coefficients $\boldsymbol\alpha=(\alpha_m),\boldsymbol\beta=(\beta_n),$ we have
	\begin{align*}\mathop{\sum_{m\sim M}\sum_{n\sim N}}_{(mn,p)=1}
		\alpha_m\beta_n\sym_k(\theta_p(h\overline{(mn)^2}))\ll 
		\|\boldsymbol\alpha\|\|\boldsymbol\beta\|(MN)^{\frac{1}{2}}p^{-\varepsilon/4},
		\end{align*}
where the implied constant depends only on $\varepsilon$ and (polynomially on) $k$.
\end{lemma}
\begin{remark} \label{rem:FKMSTypeII}
	The recent work of Fouvry, Kowalski, Michel, and Sawin~\cite[Theorem 1.1]{FKMS25} (see also~\cite[Theorem 1.3(2)]
	{FKMS25}) gives a new estimate for bilinear sums below the P\'olya--Vinogradov range. Indeed their result gives in the set-up of Lemma~\ref{lm:bilinear-primemoduli} a non-trivial upper bound with a power-saving as soon as
	\[M,N>p^{\varepsilon} \quad \text{and}\quad MN>p^{3/4+\varepsilon}.\]
	Their result applies to a very large family of trace functions, and the bound is very strong in the sense that the exponent $3/4$ corresponds to the Burgess threshold. However, we do not need that Type II result here (see also Remark~\ref{rem:GoodFKMS} below).
	
	On the other hand, in Lemma~\ref{lm:TypeI} below, we will state a consequence of a Type I estimate (i.e. a bilinear estimate with $\beta_n = 1$) from the same paper of Fouvry, Kowalski, Michel, and Sawin (see~\cite[Theorem 1.3(1)]{FKMS25}). This in turn will be used in Lemma~\ref{lem:bilinear-primevariables} below to bound Type II sums when one of the coefficients is given by the von Mangoldt function. Applying this recent deep result is not necessary for us, and could be avoided by being slightly more careful with the numerical optimization of our argument.
\end{remark}

\begin{lemma}\label{lm:TypeI}
	Let $\varepsilon \in (0,1/10)$ and  $k\in\bZ^+$. Let $p$ be a large prime, $(h,p)=1,$  
	\[
	M, N \leq p \quad \text{and} \quad MN^2 \geq p^{1+\varepsilon}.
	\]
	Then, for any coefficients $\boldsymbol\alpha=(\alpha_m)$ and any intervals $I_m \subseteq (N, 2N]$ we have
	\begin{align*}\mathop{\sum_{m\sim M}\sum_{n\in I_m}}_{(mn,p)=1}
		\alpha_m \sym_k(\theta_p(h\overline{(mn)^2}))\ll 
		\|\boldsymbol\alpha\| M^{\frac{1}{2}} N \cdot p^{-\varepsilon^2/20},
	\end{align*}
	where the implied constant depends only on $\varepsilon$ and $k$.
\end{lemma}

\begin{proof}
In case $N \leq p^{1/2+\varepsilon/8}$, the claim follows from the work of Fouvry, Kowalski, Michel and Sawin~\cite[Theorem 1.3(1)]{FKMS25} with the choice~\eqref{eq:Klchoice}, with $l = \lfloor 2/\varepsilon\rfloor+1$ and with $\varepsilon^2/100$ in the place of $\varepsilon$. The only difference is that they have $I_m = (N, 2N]$ for every $m$. However, their proof gives also our more general statement, one just has to slightly modify the proof of~\cite[Proposition 7.1]{FKMS25}.

In the remaining case $N\geq p^{\frac{1}{2}+\varepsilon/8}$, applying~\cite[Corollaire 2.9]{Mi95} to the sum over $n$ gives
$$
\mathop{\sum_{m\sim M}\sum_{n\in I_m}}_{(mn,p)=1}
\alpha_m \sym_k(\theta_p(h\overline{(mn)^2})) \ll \sum_{m \sim M}|\alpha_m| \cdot p^{\frac{1}{2}}\log p \ll 
\|\boldsymbol\alpha\| M^{\frac{1}{2}} N \cdot p^{-\varepsilon/10},
$$
and the proof is completed.
\end{proof}

Next we combine the above Type I and Type II estimates to show a bilinear estimate that works when $\beta_n = \Lambda(n)$ and is superior to the general Type II estimate (Lemma~\ref{lm:bilinear-primemoduli}) for some ranges of parameters. It may have other applications.

\begin{lemma}\label{lem:bilinear-primevariables}
	Let $\varepsilon \in (0, 1/100)$ and  $k\in\bZ^+$. Let $p$ be a large prime, $(h,p)=1,$ and assume that $M, N \in [1, p]$ satisfy
	\begin{align} \label{eq:bilprimeAssu}
	 M^2N\geq p^{1+\varepsilon},\ \ MN^2\geq p^{1+\varepsilon}.
\end{align}
	Then, for any coefficients $\boldsymbol\alpha=(\alpha_m)$ and any interval $I \subseteq (N, 2N]$, we have
	\begin{align}\label{eq:bilinearform-primesupported}
	\mathop{\sum_{m\sim M}\sum_{n\in I}}_{(mn,p)=1}
		\alpha_m \Lambda(n) \sym_k(\theta_p(h\overline{(mn)^2}))\ll 
		\|\boldsymbol\alpha\| M^{\frac{1}{2}} N \cdot p^{-\varepsilon^2/200},
	\end{align}
	where the implied constant depends only on $\varepsilon$ and $k$.
\end{lemma}

\begin{remark}
The proof of Lemma~\ref{lem:bilinear-primevariables} relies on the convolution structure of $\Lambda(n)$ via Heath-Brown's identity. Essentially the same proof would give similar results with $\Lambda$ replaced by the M\"obius function $\mu$, or convolutions of $\Lambda$ and $\mu$.

The analytic input to Lemma~\ref{lem:bilinear-primevariables} is the Type I and Type II estimates from Lemmas~\ref{lm:TypeI} and~\ref{lm:bilinear-primemoduli}, so that  Lemma~\ref{lem:bilinear-primevariables} would work for the same class of general trace functions as these.
\end{remark}

To prove Lemma \ref{lem:bilinear-primevariables} we appeal to Heath-Brown's identity (from~\cite{HB82}, see e.g.~\cite[Proposition 13.3]{IK04}) which we state for convenience.

\begin{lemma}[Heath-Brown]\label{lm:HB}
	Let $J\geqslant1$ be an integer and $Z\geqslant1$. For $n<2Z^J$ one has
	\begin{equation}\label{eq:HB}
		\Lambda(n)
		=\sum_{1\leqslant j\leqslant J}(-1)^{j-1}\binom Jj
		\sum_{\substack{r_1\dotsm r_{2j}=n \\r_1,\ldots,r_j\leqslant Z}}
		\mu(r_1)\cdots\mu(r_j)\log r_{j+1}.
	\end{equation}
\end{lemma}

\begin{proof}[Proof of Lemma \ref{lem:bilinear-primevariables}]
Since $M, N \in [1, p]$, we see from~\eqref{eq:bilprimeAssu} that actually $M, N \geq p^{\varepsilon/2}$. Write $y := MN$, so that~\eqref{eq:bilprimeAssu} becomes
\begin{equation} \label{eq:Nlowupy}
\frac{p^{1+\varepsilon}}{y} \leq N \leq \frac{y^2}{p^{1+\varepsilon}}.
\end{equation}
Note that this range is non-trivial only for $y \geq p^{2(1+\varepsilon)/3}$ which we can assume from now on.

By Heath-Brown's identity with $J = 20$ and $Z =(2N)^{1/J}$ and dyadic splitting, it suffices to show that, for any $j \leq 20$ and $R_1, \dotsc, R_{2j}$ with $R_1 \dotsm R_{2j} \asymp N$ and $R_1, \dotsc, R_j \leq 2N^{1/20}$, we have
	\begin{align*}\mathop{\sum_{m\sim M}\sum_{\substack{r_1 \dotsm r_{2j} \in I \\ r_i \sim R_i}}}_{(mr_1 \dotsm r_{2j},p)=1}
	\alpha_m \mu(r_1)\cdots\mu(r_j)\log r_{j+1} \sym_k(\theta_p(h\overline{(m r_1 \dotsm r_{2j})^2}))\ll 
	\|\boldsymbol\alpha\| M^{\frac{1}{2}} N \cdot p^{-\varepsilon^2/190}.
\end{align*}

 Now, after separating variables via Perron's formula, Lemma~\ref{lm:bilinear-primemoduli} immediately implies the claim if there exists $i \in \{1, \dotsc, 2j\}$ such that 
 \[
 p^{\varepsilon^2/2} \leq R_i \leq \frac{y}{p^{1/2+\varepsilon^2/2}}.
 \]
 Thus we can assume that, for each $i \in \{1, \dotsc, 2j\}$, 
 \[
 R_i < p^{\varepsilon^2/2}  \quad \text{or} \quad R_i > \frac{y}{p^{1/2+\varepsilon^2/2}}.
 \]
 Recall that $R_1 \dotsm R_{2j} \asymp N$. Thus, by~\eqref{eq:Nlowupy}, we see that there is exactly one index, say $i_0$ for which the latter alternative holds, and furthermore
 \[
 R_{i_0} \gg \frac{N}{p^{39 \cdot \varepsilon^2/2}} \geq \frac{p^{1+\varepsilon/2}}{y} \implies \frac{y}{R_{i_0}} \cdot R_{i_0}^2 \gg p^{1+\varepsilon/2}.
 \]
We see from here that $R_{i_0} > Z$, so that we must have $i_0 \in \{j+1, \dotsc, 2j\}$. Hence we can apply Lemma~\ref{lm:TypeI} with $M \asymp y/R_{i_0}$ and $N = R_{i_0}$ and $\varepsilon/3$ in place of $\varepsilon$.
\end{proof}

\subsection{Symmetric powers with composite modulus}

Suppose $q=p_1p_2\cdots p_s$ with $p_1>p_2>\cdots>p_s$ being distinct primes. For any $\bk=(k_1,k_2,\cdots,k_s)\in\bZ_+^s,$ and $\ba=(a_1,a_2,\cdots,a_s)\in\bZ^s$ with $(a_i,p_i)=1$ for all $1\leqslant i\leqslant s,$ and arbitrary coefficients $\balpha=(\alpha_m),\bbeta=(\beta_n),\bgamma=(\gamma_{m,n})$ with $m\equiv m'\bmod n\Rightarrow\gamma_{m,n}=\gamma_{m',n},$ define the bilinear form
\begin{align}\label{eq:twistedbilinearform}
	\cT(\balpha,\bbeta,\bgamma;q,\bk,\ba)
	&=\mathop{\sum_{m\sim M}\sum_{n\sim N}}_{(mn,q)=1}\alpha_m\beta_n\gamma_{m,n}
	\prod_{1\leqslant i\leqslant s}\sym_{k_i}(\theta_{p_i}(a_i\overline{(mn)^2})).\end{align}
If $\bgamma\equiv1,$ one may generalize Lemma \ref{lm:bilinear-primemoduli} to square-free moduli with a bit of effort. The appearance of the twist $\bgamma$ makes the estimates for $\cT(\balpha,\bbeta,\bgamma;q,\bk,\ba)$ more subtle.
We first recall the following estimate of Fouvry and Michel \cite[Proposition 7.2]{FM07} using $\ell$-adic cohomology.

\begin{lemma}\label{lm:bilinearform-twisted-compositemoduli}
	Let $M,N\geqslant1.$ With the above convention, we have
	\begin{align*}
		\cT(\balpha,\bbeta,\bgamma;q,\bk,\ba)
		&\ll c(\mathbf{k}) \|\balpha\|\|\bbeta\|\|\bgamma\|_\infty(MN)^{\frac{1}{2}}(q^{-\frac{1}{8}}+N^{-\frac{1}{4}}q^{\frac{1}{8}}+M^{-\frac{1}{2}}N^{\frac{1}{2}}),\end{align*}
		where $c(\mathbf{k}):=2^s 5^{s/4}\prod_{i=1}^s(k_i+1)$ and the implied constant is absolute.
\end{lemma}

In fact, the original version in Fouvry and Michel \cite[Proposition 7.2]{FM07} is formulated with $a_i\equiv \overline{(q/p_i)^2}\bmod{p_i},$ but the argument therein applies to any $a_i$ coprime to $p_i$.

Lemma \ref{lm:bilinearform-twisted-compositemoduli} implies a non-trivial upper bound for $\cT(\balpha,\bbeta,\bgamma;q,\bk,\ba)$ as soon as
\begin{align*}
	M>N\log q,\ \ N>q^{\frac{1}{2}}\log q.
\end{align*}
The second restriction is related to the P\'olya--Vinogradov barrier. When $s>1$, the factorization of $q$ allows us to improve the applicability range of the preceding estimate by the $q$-analogue of van der Corput's method --- after eliminating the twist $\gamma_{m,n}$, we are able to apply the $A^JB$-estimate of Wu and Xi \cite[Theorem 8.1]{WX21}.

\begin{lemma}\label{lm:bilinearform-twisted-factorization}
	Keep the above conventions. Let $1<J\leqslant s$ be a fixed integer, and write
	\begin{align*}
		q=q_1\cdots q_J
	\end{align*}
	with $q_1,\cdots,q_J$ being pairwise coprime positive integers. Then we have
	\begin{align*}
		\cT(\balpha,\bbeta,\bgamma;q,\bk,\ba)
		&\ll \|\boldsymbol\alpha\|\|\boldsymbol\beta\|\|\bgamma\|_\infty
		(MN)^{\frac{1}{2}}q^\varepsilon \cdot \Delta
	\end{align*}
	for any $\varepsilon>0,$ where
	\begin{align*}
		\Delta
		=q^{-\frac{1}{8}}+\sum_{j=1}^{J-1}\Big(\frac{q_{J+1-j}}{N}\Big)^{2^{-j-2}}+\Big(\frac{q_1}{N^2}\Big)^{2^{-J-2}}+M^{-\frac{1}{2}}N^{\frac{1}{2}}.
	\end{align*}
	Here the implied constant depends at most on $s,$ $\bk$ and $\varepsilon.$
\end{lemma}
Lemma \ref{lm:bilinearform-twisted-factorization} implies a non-trivial upper bound for $\cT(\balpha,\bbeta,\bgamma;q,\bk,\ba)$ as soon as, for some fixed $\xi > 0$,
\begin{align*}
M>N q^\xi,\ \ N>q_1^{\frac{1}{2}}q^{\xi},\ \ \text{and} \ \ N>q_j q^\xi \,\text{  for }  j\in \{2, \dotsc, J\}.
\end{align*}

\begin{remark}
With more effort we could show that the implied constant in Lemma~\ref{lm:bilinearform-twisted-factorization} depends polynomially on $\bk$  (as it does in Lemma~\ref{lm:bilinearform-twisted-compositemoduli}).
\end{remark}

\proof[Proof of Lemma~\ref{lm:bilinearform-twisted-factorization}] We may assume that $\alpha_m=0$ if $(m,q)>1,$ and $\beta_n=0$ if $(n,q)>1.$ We may also assume $M\geqslant N,$ since otherwise the claim is trivial. Furthermore, we can assume that $N \leq q$ since otherwise the claim follows from Lemma~\ref{lm:bilinearform-twisted-compositemoduli}.

Write $\cT=\cT(\balpha,\bbeta,\bgamma;q,\bk,\ba).$
For $p=p_i\mid q,$ write $k_p=k_i$ and $a_p=a_i,$ and define $K_p, K \colon \mathbb{N} \to \mathbb{R}$ by
\begin{align*}
	K_p(h)=\begin{cases}
		\sym_{k_p}(\theta_p(a_p\overline{h^2})),&p\nmid h,\\
		0,&p\mid h,
	\end{cases}
	\qquad K(h)=\prod_{p\mid q}K_p(h).
\end{align*}
Hence
\begin{align*}
	\cT=\sum_{m\sim M}\sum_{n\sim N}\alpha_m\beta_n\gamma_{m,n}K(mn).
\end{align*}

By the Cauchy--Schwarz inequality and the periodicity of $\gamma_{m,n},$
\begin{align*}
	|\cT|^2
	&\leqslant\|\boldsymbol\beta\|^2 \sum_{n\sim N}
	\Big|\sum_{a\bmod n}\gamma_{a,n}
	\sum_{\substack{m\sim M\\m\equiv a\bmod n}}\alpha_mK(mn)\Big|^2\\
	&\leqslant \|\boldsymbol\beta\|^2 \|\bgamma\|_\infty^2 \sum_{n\sim N}n\sum_{a\bmod n}
	\Big|\sum_{\substack{m\sim M\\m\equiv a\bmod n}}\alpha_mK(mn)\Big|^2.
\end{align*}
Squaring out, switching summations, and writing $m_2-m_1 = t \cdot n$, we obtain
\begin{align}
	|\cT|^2
	&\ll \|\boldsymbol\beta\|^2 \|\bgamma\|_\infty^2 N\sum_{n\sim N}\mathop{\sum\sum}_{\substack{m_1,m_2\sim M\\m_1\equiv m_2\bmod n}}\alpha_{m_1}\overline{\alpha_{m_2}}K(m_1n)\overline{K(m_2n)}\nonumber\\
	&\ll\|\boldsymbol\beta\|^2 \|\bgamma\|_\infty^2 N
	\Big(N\|\boldsymbol\alpha\|^2+\sum_{1\leqslant |t|\leqslant M/N}|T_t|\Big),\label{eq:twisted-factorization-reduction}
\end{align}
where
\begin{align*}
	T_t=\mathop{\sum\sum\sum}_{\substack{m_1,m_2\sim M,~n\sim N\\m_2-m_1=tn}}
	\alpha_{m_1}\overline{\alpha_{m_2}} K(m_1n)\overline{K(m_2n)}.
\end{align*}

Again by the Cauchy--Schwarz inequality, we get
\begin{align*}
	|T_t|^2
	&\leqslant \|\boldsymbol\alpha\|^2\mathop{\sum\sum\sum}_{\substack{m_1,m_1',m_2\sim M,~n,n'\sim N\\m_2-m_1=tn,~m_2-m_1'=tn'}}
	\alpha_{m_1}\overline{\alpha_{m_1'}} K(m_1n)\overline{K(m_2n)K(m_1'n')}K(m_2n').
\end{align*}
Note that the above restrictions imply $m_1'-m_1=t(n-n').$
Putting $n-n'=d$ and $m_2=m_1+tn,$ we obtain
\begin{align}\label{eq:Tt-cC-correlation}
	|T_t|^2
	&\leqslant \|\boldsymbol\alpha\|^2\sum_{1 \leqslant |d|\leqslant N}\sum_{\substack{m_1\sim M\\ m_1'=m_1+td\sim M\\ (m_1m_1',q)=1}}
	|\alpha_{m_1}\alpha_{m_1'}||\cC(t,d,m_1,m_1')| + O(\|\boldsymbol\alpha\|^4 N),
\end{align}
where
\begin{align}\label{eq:twisted-factorization-correlation}
	\cC(t,d,m_1,m_1')=\sum_{\substack{n,n-d\sim N\\ m_1+tn\sim M}}\prod_{p\mid q}L_p(n)
\end{align}
with
\begin{align*}
L_p(x)=K_p(m_1x)\overline{K_p((m_1+tx)x)K_p((m_1+td)(x-d))}K_p((m_1+tx)(x-d)).
\end{align*}
Note that the last sum over $n$ runs over an interval of length at most $N$.

To bound $\cC(t,d,m_1,m_1')$ in \eqref{eq:twisted-factorization-correlation} we would like to  apply \cite[Theorem 8.1]{WX21}, and we now verify the required geometric conditions.
To this end, we put $b_J=\prod_{p\leqslant2^{J+4}}p$ and, for $d\neq0,$ put $\delta_0=(b_Jtd,q).$ 
Choose a prime $p\mid q/\delta_0.$ Let $\cK\ell_2$ denote the rank two Kloosterman sheaf, normalized to have weight zero. In particular, $p>2^{J+4}$ and $p\nmid td.$ Put $c_p\equiv-m_1\overline{t}\bmod p.$ The four underlying rank two Kloosterman sheaves in \eqref{eq:twisted-factorization-correlation} are pulled back by
\begin{align*}
	f_1(x)&=\frac{a_p}{m_1^2x^2},&
	f_2(x)&=\frac{a_p}{(m_1+tx)^2x^2},\\
	f_3(x)&=\frac{a_p}{(m_1+td)^2(x-d)^2},&
	f_4(x)&=\frac{a_p}{(m_1+tx)^2(x-d)^2}.
\end{align*}
Write $\cH_i=f_i^*\cK\ell_2$ for $1\leqslant i\leqslant4.$ Their finite wild ramification loci are, respectively,
\begin{align*}
	\{0\},\qquad\{0,c_p\},\qquad\{d\},\qquad\{d,c_p\}.
\end{align*}
The points $0,d,c_p$ are distinct because $p\nmid tdm_1m_1'.$ The maps $f_i$ are nonconstant and separable. On suitable open sets they give finite \'etale covers, and their pullbacks therefore retain the geometric monodromy group $\SL_2$ of the Kloosterman sheaf; see \cite{Ka88}.

At each finite pole, the wild inertia representation of such a rank two pullback is the sum of two distinct characters $\vartheta,\vartheta^{-1}$ of order $p,$ and its slopes are at most $1.$ It is tamely ramified at infinity. These local descriptions follow by pulling back the local monodromy of the Kloosterman sheaf by a map with a double pole; see \cite[Lemme 7.1 and its proof]{FM07}. A rank one twist cannot make the wild inertia scalar at one of these poles. Consequently, the four sheaves are pairwise non-isomorphic up to a rank one twist, since their finite projective wild ramification loci are distinct. The Goursat--Kolchin--Ribet criterion gives the product group $\SL_2^4$; see \cite[Remark 2.2 and Lemma 2.4]{FKM15b}.
It follows that the middle extension of
\begin{align}\label{eq:tensorsheaf}
	\cG_p=\bigotimes_{1\leqslant i\leqslant 4}\Sym^{k_p}\cH_i
\end{align}
is geometrically irreducible of rank $(k_p+1)^4>1,$ with conductor $\fc(\cG_p)\ll(k_p+1)^4.$ It has rank at least two and is therefore $\infty$-amiable in the sense of \cite[Definition 2.5 and Remark 2.7]{WX21}. 

For each prime $p\mid q/\delta_0,$ denote by $G_p$ the trace function of the middle extension of $\cG_p$ given by \eqref{eq:tensorsheaf}. In fact, $G_p$ and $L_p$ coincide on $\bF_p\setminus\cE(p)$  with $\cE(p)=\{0,d,c_p\}$. To this end, we  write
\begin{align*}
L_p=G_p\cdot (1-\mathbf{1}_{\cE(p)}).
\end{align*}
We also put
\begin{align*}
W_{\delta_0}(x)=\prod_{p\mid \delta_0}L_p(x).
\end{align*}
We now have
\begin{align*}
\cC(t,d,m_1,m_1')
&=\sum_{\substack{n,n-d\sim N\\ m_1+tn\sim M}}W_{\delta_0}(n)\prod_{p\mid q/\delta_0}G_p(n)\cdot (1-\mathbf{1}_{\cE(p)}(n))\\
&=\sum_{v\mid q/\delta_0}\mu(v)\sum_{\substack{n,n-d\sim N\\ m_1+tn\sim M}}W_{v\delta_0}(n)\prod_{p\mid q/v\delta_0}G_p(n)
\end{align*}
with
\begin{align*}
W_{v\delta_0}(x)=W_{\delta_0}(x)\prod_{p\mid v}G_p(x)\mathbf{1}_{\cE(p)}(x).
\end{align*}

For each $v\mid q/\delta_0,$ we are in a good position to apply  \cite[Theorem 8.1]{WX21} with
\begin{align*}
	(q,~\delta,~q_j)\leftarrow (q/v\delta_0,~v\delta_0,~q_j/(q_j,v\delta_0)).
\end{align*}
Due to the support of $W_{v\delta_0},$  we have the trivial bound $\|\widehat{W}_{v\delta_0}\|_{\infty}\ll_{\bf{k}} \sqrt{\delta_0/v}$ in the notation of~\cite{WX21}. Summing over $v\mid q/\delta_0$, we find
\begin{align*}
	\cC(t,d,m_1,m_1')
	&\ll N^{1+\varepsilon}
	\left(\sqrt{\frac{\delta_0}{q}}+\delta_0\sqrt{\frac{q_J}{N}}+\sum_{j=2}^{J-1}\Big(\frac{q_{J+1-j}}{N}\Big)^{2^{-j}}+\Big(\frac{q_1}{N^2}\Big)^{2^{-J}}\right).
\end{align*}

Return to~\eqref{eq:Tt-cC-correlation}. We now find
\begin{align*}
	|T_t|^2
	&\ll \|\boldsymbol\alpha\|^4N+\|\boldsymbol\alpha\|^2N^{1+\varepsilon}\sum_{1\leqslant |d|\leqslant N}\sum_{\substack{m_1\sim M\\ m_1'=m_1+td\sim M}}
	|\alpha_{m_1}|^2\\
	&\ \ \ \ \times
	\left(\sqrt{\frac{(td,q)}{q}}+(td,q)\sqrt{\frac{q_J}{N}}+\sum_{j=2}^{J-1}\Big(\frac{q_{J+1-j}}{N}\Big)^{2^{-j}}+\Big(\frac{q_1}{N^2}\Big)^{2^{-J}}\right)\\
	&\ll \|\boldsymbol\alpha\|^4N+\|\boldsymbol\alpha\|^4N^{2+\varepsilon}\left(\sqrt{\frac{(t,q)}{q}}+(t,q)\sqrt{\frac{q_J}{N}}+\sum_{j=2}^{J-1}\Big(\frac{q_{J+1-j}}{N}\Big)^{2^{-j}}+\Big(\frac{q_1}{N^2}\Big)^{2^{-J}}\right).
\end{align*}
Combining this estimate with~\eqref{eq:twisted-factorization-reduction}, we obtain
\begin{align*}
	|\cT|^2
	&\ll(\|\boldsymbol\alpha\|\|\boldsymbol\beta\|\|\bgamma\|_\infty N)^2+(\|\boldsymbol\alpha\|\|\boldsymbol\beta\|\|\bgamma\|_\infty)^2MNq^{\varepsilon}\left(q^{-\frac{1}{4}}+\sum_{j=1}^{J-1}\Big(\frac{q_{J+1-j}}{N}\Big)^{2^{-j-1}}+\Big(\frac{q_1}{N^2}\Big)^{2^{-J-1}}\right).
\end{align*}
Taking the square root, we obtain the desired bound in the lemma.
\endproof

\section{Vertical equidistribution of Kloosterman sums}
\subsection{The set-up} \label{ssec:EquiSet-up}
We normalize the Kloosterman sum by
\[\mathcal{C}(a;n):=2^{-\omega(n)}\kl(\overline{a^2},n)\]
for $(a,n)=1.$ Hence $|\mathcal{C}(a;n)|\leqslant 1$ for all square-free $n$ and, for $(a,bc)=(b,c)=1,$ the Chinese remainder theorem yields
\begin{align*}
	\mathcal{C}(a;bc)=\mathcal{C}(ac;b)\mathcal{C}(ab;c).
\end{align*}

Fix $r \geq 2$. Consider a square-free number $n$ with $\Omega(n) = r$ and write it as $n = p_1 \dotsm p_r$ with $p_1 > \dotsb > p_r$. By the above
\[
\mathcal{C}(1; n) = \mathcal{C}(p_2 \dotsm p_r; p_1) \mathcal{C}(p_1; p_2 \dotsm p_r) = \mathcal{C}(p_2 \dotsm p_r; p_1) \cdot \prod_{j = 2}^r \mathcal{C}(n/p_j; p_j).
\]
Here we expect that $\mathcal{C}(p_2 \dotsm p_r; p_1)$ is equidistributed with respect to the measure $\mu^{(1)}$ on $[-1,1]$ defined via
\begin{align*}
	\ud\mu^{(1)}(x)=\frac{2}{\pi}\sqrt{1-x^2}\ud x.
\end{align*}
Similarly, we expect that $\mathcal{C}(p_1; p_2 \dotsm p_r)$ is equidistributed with respect to the measure $\mu^{(r-1)}$, where, for $j \geq 2$ we define the measure $\mu^{(j)}$ on $[-1,1]$ recursively via
\begin{align*}
	\int f(z)\ud \mu^{(j)}(z)
	=\iint f(xy) \ud\mu^{(1)}(x) \ud\mu^{(j-1)}(y).
\end{align*}

For fixed $r\geqslant2$ and $\eta \in (0, 1/2]$, define
\begin{align*}
	A_r(\eta):=\{(\kappa_1,\dotsc,\kappa_{r-1})\in(\eta,1]^{r-1} \colon \kappa_1 > \kappa_2 > \dotsc > \kappa_{r-1} > 1-\kappa_1-\dotsc-\kappa_{r-1} > \eta  \}
\end{align*}
and, for $\kappa_1, \dotsc, \kappa_{r} \in (\eta, 1)$, define
\begin{align*}
\cP^r(X, \kappa_1, \dotsc, \kappa_{r})
&:=\bigl\{\bp=(p_1,\dotsc,p_r)\in \mathbb{P}^r \colon \mu^2(p_1 \dotsm p_r) =1, \\ 
& \qquad p_j \in (X^{\kappa_j}, X^{\kappa_j}(1+(\log X)^{-1})] \,  \text{ for $j \in \{1, \dotsc, r\}$} \bigr\}.
\end{align*}

\subsection{Equidistribution with composite modulus}

The following proposition shows that $\mathcal{C}(p_1; p_2\cdots p_r)$ equidistributes under certain conditions.

\begin{proposition}\label{prop:reverse-joint-equidistribution}
Let $\xi > 0$ and $\eta > 0$ be fixed and let $r \in [2, 1/\eta]$ be a fixed integer. For $j \in \{2, \dotsc, r\}$, and $\bp=(p_1,p_2,\cdots,p_r)$, define
	\begin{align*}
		Z_j(\bp):=\mathcal{C}\left(p_1 \dotsm p_r/p_j; p_j\right).
	\end{align*}
	Let  $(\kappa_1, \dotsc, \kappa_{r-1}) \in A_r(\eta)$ and $\kappa_r = 1-\kappa_1-\dotsb-\kappa_{r-1}+O(1/\log X)$ be such that
	\begin{equation} \label{eq:kappajcondition}
	\kappa_j \geq \kappa_{j+1}+\xi \quad \text{for all $j \in \{1, \dotsc, r-1\}$.}
	\end{equation}
	
	 As $\bp=(p_1,p_2,\cdots,p_r)$ runs over $\cP^r(X, \kappa_1, \dotsc, \kappa_{r})$, the vector $(Z_2(\bp),\cdots,Z_r(\bp))$ becomes equidistributed with respect to the product measure
	$(\mu^{(1)})^{\otimes(r-1)}.$ 
\end{proposition}

\proof
Write $\cP^r(X) := \cP^r(X, \kappa_1, \dotsc, \kappa_{r})$ and $\theta_j:=\theta_{p_j}(\overline{(p_1 \dotsm p_r/p_j)^2})$ for $2\leqslant j\leqslant r.$
Thus $Z_j=\cos\theta_j.$ By Weyl's criterion, it suffices to prove a power-saving upper bound for the sum
\begin{align*}
	\Sigma:=\sum_{\bp\in\cP^r(X)}\prod_{2\leqslant j\leqslant r}\sym_{k_j}(\theta_j),
\end{align*}
where $k_2,\cdots,k_r$ are fixed nonnegative integers, not all zero.

Put $I=\{j\in\{2,\cdots,r\}:k_j>0\}$ and let $\nu = \min I$. If $I=\{\nu\},$ then
\begin{align*}
	\Sigma=\sum_{\bp\in\cP^r(X)}\sym_{k_\nu}(\theta_\nu)=\sum_{\bp\in\cP^r(X)}\sym_{k_\nu}\theta_{p_\nu}(\overline{(p_1\dotsm p_r/p_\nu)^2}).
\end{align*}
In this case the claim follows from Lemma \ref{lm:linearform-primevariable-primemoduli} with
\[
p = p_\nu, \quad \ell = p_1, \quad h = \overline{(p_2 \dotsm p_r/p_\nu)^2}.
\]

We henceforth assume $I\neq \{\nu\},$ i.e. $|I| \geq 2$. We now take
\begin{align*}
	m=p_1,\qquad n=p_\nu,\qquad
	q=\prod_{\substack{j\geq \nu +1 \\ j \in I}}p_j>X^\eta,\qquad
	h=\prod_{\substack{2\leqslant j\leqslant r\\j\notin I}}p_j.
\end{align*}
For each $p=p_j\mid q,$ set $a_p\equiv \overline{(hq/p)^2}\bmod p.$
The sum $\Sigma$ then becomes a sum of bilinear forms of the shape~\eqref{eq:twistedbilinearform} with
\begin{align*}
	\gamma_{m,n}=\sym_{k_\nu}(\theta_{n}(\overline{(hqm)^2})),
\end{align*}
and $\balpha,\bbeta$ given by the indicator functions arising from the definition of $\cP^r(X).$
This coefficient is periodic in $m$ modulo $n$ and satisfies $|\gamma_{m,n}|\leqslant k_\nu+1.$ 
If $s:= |I|-1 = \omega(q)\leqslant2,$ a power-saving upper bound for $\Sigma$ follows directly from Lemma \ref{lm:bilinearform-twisted-compositemoduli}. If $s\geqslant3,$ factor $q=q_1\cdots q_J$ with $J=s-1,$ taking $q_1$
to be the product of the two smallest prime factors and each of
$q_2,\ldots,q_J$ to be one of the remaining prime factors. Now a power-saving upper bound for $\Sigma$ follows from Lemma \ref{lm:bilinearform-twisted-factorization}.
\endproof

As an application of Proposition~\ref{prop:reverse-joint-equidistribution} we already get reasonably good upper bound information: Let $(\kappa_1,\ldots,\kappa_{r-1})\in A_r(\eta)$ and $\kappa_r$ be such that~\eqref{eq:kappajcondition} holds for some fixed $\xi$ and
\[
\sum_{\substack{\bp\in\cP^r(X, \kappa_1,\dotsc, \kappa_r)}} \psi\!\left(\frac{p_1 \dotsm p_r}{X}\right) \gg \frac{X}{\log^{2r} X}.
\]
Now by the Weil bound
\[
|\mathrm{Kl}(1, p_1 \dotsm p_r)| = |\mathrm{Kl}(\overline{p_1^2}, p_2 \dotsm p_r)| \cdot |\mathrm{Kl}(\overline{(p_2 \dotsm p_r)^2}, p_1)| \leq 2 |\mathrm{Kl}(\overline{p_1^2}, p_2 \dotsm p_r)|,
\]
and Proposition~\ref{prop:reverse-joint-equidistribution} gives
\begin{equation} \label{eq:UpSump1prWeil+}
	\frac{\sum_{\substack{\bp\in\cP^r(X, \kappa_1,\dotsc, \kappa_r)}} \psi\!\left(\frac{p_1 \dotsm p_r}{X}\right) |\mathrm{Kl}(1, p_1 \dotsm p_r)|}{\sum_{\substack{\bp\in\cP^r(X, \kappa_1,\dotsc, \kappa_r)}} \psi\!\left(\frac{p_1 \dotsm p_r}{X}\right)} \leq  2 \left(\frac{8}{3\pi}\right)^{r-1}+o(1).
\end{equation}

\subsection{Equidistribution with prime modulus}
In some parts of $A_r(\eta)$ we can do better than use the Weil bound, and also get lower bounds. Next we define these ``good regions". Let $\delta>0$ be small but fixed and
\begin{align*}
	G_{2}(\eta)&:= \left\{(\kappa_1)\in A_2(\eta) \colon \kappa_1<\frac47-\delta\right\}, \\
	G_3(\eta) &:= \left\{(\kappa_1,\kappa_2)\in A_3(\eta) \colon \kappa_1 < \max\left\{2 \kappa_2, \frac{2}{3}-\frac{\kappa_2}{3}\right\}-\delta\right\},
\end{align*}
and for $r \geq 4$, let
\begin{align*}
	G_{r}(\eta) &= \left\{(\kappa_1,\dotsc,\kappa_{r-1})\in A_r(\eta) \colon 3 \kappa_1 + 2(1-\kappa_1-\dotsc-\kappa_{r-1}) < 2-\delta \right\}.
\end{align*}
For $r \geq 2$, define $B_r(\eta) = A_r(\eta) \setminus G_r(\eta)$.

Recall from~\eqref{eq:H1H2def} and~\eqref{eq:H2jdef} the quantities $H_1(X)$ and $H_{2,j}(X)$ for $j \in \{1, 2, 3\}$ that we need to bound. When treating $H_1(X)$ and $H_{2, 1}(X)$ we will take $\eta = \gamma$ and in treating $H_{2, 2}(X)$ we will take $\eta = \delta$.

\begin{remark} \label{rem:WhenAlwaysGood}
	Note that whenever $r \geq 4$ and $\mathbf{\kappa} = (\kappa_1, \dotsc, \kappa_{r-1}) \in A_r(\eta)$ is such that $\kappa_1  < \frac{2}{3}-\frac{2}{3r}-\delta/3$, we have $\mathbf{\kappa} \in G_r(\eta)$. In particular this holds when $\kappa_1  < 1/2-\delta/3$.
\end{remark}

\begin{remark} \label{rem:GoodFKMS}
If we used the Type II information arising from the work of Fouvry, Kowalski, Michel, and Sawin~\cite[Theorem 1.1]{FKMS25} discussed in Remark~\ref{rem:FKMSTypeII}, we could include in $G_r(\eta)$ the whole region $\kappa_1 < 4/7-\delta$. However, doing this would affect our numerical bounds very little. 	
\end{remark}
\begin{proposition}\label{prop:final-equidistribution-modprime}
	Let $\delta, \eta > 0$ be fixed and let $r \in [2, 1/\eta]$ be a fixed integer. Let  $(\kappa_1, \dotsc, \kappa_{r-1}) \in G_r(\eta)$ and $\kappa_r = 1-\kappa_1-\dotsb-\kappa_{r-1}+O(1/\log X).$ As $\bp=(p_1,p_2,\dotsc,p_r)$ runs over $\cP^r(X, \kappa_1, \dotsc, \kappa_{r})$, the normalized Kloosterman sum $\mathcal{C}(p_2 \dotsm p_r; p_1)$ becomes equidistributed with respect to the measure
	$\mu^{(1)}.$ 
\end{proposition}

\begin{proof}
	 By Weyl's criterion, it suffices to prove a power-saving upper bound for the sum
	\begin{align*}
	\sum_{\bp\in\cP^r(X, \kappa_1,\dotsc, \kappa_r)} \sym_{k}(\theta_{p_1}(\overline{(p_2 \dotsm p_r)^2})),
	\end{align*}
	where $k \in \mathbb{Z}_+$ is fixed.
The case $r=2$ follows directly from Lemma \ref{lm:linearform-primevariable-primemoduli}.

We now consider $r=3.$ If $\kappa_1 < 2\kappa_2 - \delta$, the claim follows from Lemma \ref{lm:bilinear-primemoduli}. On the other hand, if 
$\kappa_1 < \frac{2}{3}-\frac{\kappa_2}{3}-\delta$, then, since $\kappa_3 = 1-\kappa_1-\kappa_2+O(1/\log X)$,
\begin{align*}
	\kappa_2+2\kappa_3>\kappa_1+\delta,
\end{align*}
and we can apply Lemma~\ref{lem:bilinear-primevariables} with $N=X^{\kappa_3}$. The weights given by the von Mangoldt function can be removed easily by partial summation, and higher powers of primes contribute negligibly.

For $r \geq 4$ we apply Lemma \ref{lm:bilinear-primemoduli} with
\begin{align*}
	m = p_r, \qquad n=p_2\cdots p_{r-1},
\end{align*}
and the claim follows.
\end{proof}

\section{Bounds for the joint average via the rearrangement inequality}
The following rearrangement type inequality, introduced to this context by Matom\"{a}ki \cite{Ma11}, allows us to derive upper and lower bounds for sums of products of two sequences, provided both sequences are known to be equidistributed with respect to some measures.

\begin{lemma}\label{lm:Matomaki}
	Assume that the sequences $(a_n)_{n\leqslant N}$ and $(b_n)_{n\leqslant N}$ contained
	in $[0,1]$  equidistribute with respect to some absolutely continuous measures $\mu_a$ and $\mu_b$, respectively, as $N\rightarrow+\infty$. Then
	\begin{align*}(1+o(1))\int_0^1x\cdot y(x)\ud\mu_a([0,x]) \leqslant\frac{1}{N}\sum_{n\leqslant N}a_nb_n\leqslant
		(1+o(1))\int_0^1x\cdot z(x)\ud\mu_a([0,x]),\end{align*}
	where $y(x)$ is the smallest solution to the equation $\mu_b([y,1])=\mu_a([0,x])$ and
	$z(x)$ is the largest solution to the equation $\mu_b([0,z])=\mu_a([0,x])$.
\end{lemma}

When we apply this to our Sato--Tate distributions, we meet
\begin{equation} \label{eq:LUkldef}
	L_{k, \ell} :=  \int_0^1 x\cdot y_{k, \ell}(x) d\mu^{(\ell)}([-x, x]) \quad \text{and} \quad 	U_{k, \ell} :=  \int_0^1 x\cdot z_{k, \ell}(x) d\mu^{(\ell)}([-x, x]),
\end{equation}
where $y_{k, \ell}(x)$ is the unique solution to the equation
\[
\mu^{(\ell)}([-x, x]) = \mu^{(k)}([-1, -y] \cup [y, 1]) = 1- \mu^{(k)}([-y, y]),
\]
and $z_{k, \ell}(x)$ is the unique solution to the equation
\[
\mu^{(\ell)}([-x, x]) = \mu^{(k)}([-z, z]).
\]

Consider $(\kappa_1,\ldots,\kappa_{r-1})\in G_r(\eta)$ and $\kappa_r = 1-\kappa_1-\dotsb-\kappa_{r-1} + O(1/\log X)$ such that~\eqref{eq:kappajcondition} holds and
\[
\sum_{\substack{\bp\in\cP^r(X, \kappa_1,\dotsc, \kappa_r)}} \psi\!\left(\frac{p_1 \dotsm p_r}{X}\right) \gg \frac{X}{\log^{2r} X},
\]
so that Propositions~\ref{prop:reverse-joint-equidistribution} and~\ref{prop:final-equidistribution-modprime} are both applicable. Combining them with the rearrangement inequality from Lemma \ref{lm:Matomaki} gives
\begin{equation} \label{eq:LowUpSump1pr}
	2^r L_{1, r-1} - o(1) \leq \frac{\sum_{\substack{\bp\in\cP^r(X, \kappa_1,\dotsc, \kappa_r)}} \psi\!\left(\frac{p_1 \dotsm p_r}{X}\right) |\mathrm{Kl}(1, p_1 \dotsm p_r)|}{\sum_{\substack{\bp\in\cP^r(X, \kappa_1,\dotsc, \kappa_r)}} \psi\!\left(\frac{p_1 \dotsm p_r}{X}\right)} \leq  2^r U_{1, r-1} + o(1)
\end{equation}
with $L_{1,r-1},U_{1,r-1}$ given by~\eqref{eq:LUkldef}.

\subsection{Bounds for $L_{1, r-1}$ and $U_{1, r-1}$}

We need $L_{1, r-1}$ only for $r \in \{2, 3\}$ and we have from~\cite[Section 4.2]{Xi15}
\begin{equation} \label{eq:Llower}
  L_{1, 1} \geq 0.11109, \, L_{1, 2} \geq 0.03557.
\end{equation}

We could numerically compute upper bounds for $U_{1, r-1}$, but doing this rigorously would require careful programming. In fact, for our purposes it suffices to use upper bounds arising from the following lemma. These are numerically easy to obtain.

\begin{lemma} \label{le:U1h-1Bound1}
Let $h \geq 2$ be an integer, let $a > 1$ be a real number and let $b=a/(a-1)$.  Then
\begin{equation}\label{eq:Holder78}
	U_{1,h-1}\leq \widetilde{U}_{1,h-1}(a),
\end{equation}
where
\[
\widetilde{U}_{1, h-1}(a) = m(a)^{1/a}m(b)^{(h-1)/b}
\]
with
\[
m(t):=\frac{\Gamma((t+1)/2)}{\sqrt\pi\,\Gamma((t+4)/2)}.
\]
\end{lemma}
\begin{proof}
For $\ell \in \mathbb{N}$, define the function $F_\ell(x) := \mu^{(\ell)}([-x, x])$ and its inverse $G_\ell(y) := F_\ell^{-1}(y)$. By definition,
\begin{equation} \label{eq:U1h-1z}
U_{1, h-1} =  \int_0^1 x\cdot z_{1, h-1}(x) dF_{h-1}(x),
\end{equation}
where $z_{1, h-1}(x)$ is the unique solution to the equation
\[
F_{h-1}(x) = F_{1}(z_{1, h-1}(x)) \iff z_{1,h-1}(x) = G_{1}(F_{h-1}(x)).
\]
Substituting $u = F_{h-1}(x)$ into~\eqref{eq:U1h-1z} and applying H\"older's inequality, we obtain
\begin{equation} \label{eq:UkellGellGk}
	U_{1, h-1} =  \int_0^1 G_{h-1}(u) G_{1}(u) du \leq \left(\int_0^1 G_1(u)^a du\right)^{1/a} \left(\int_0^1 G_{h-1}(u)^b du\right)^{1/b}.
\end{equation}
Substituting $u = F_\ell(x)$, we see that, for every $\ell \in \mathbb{N}$ and $t > 1$,
\[
  \int_0^1 G_{\ell}(u)^t du =   \int_0^1 x^t d F_{\ell}(x) = \int_{-1}^1 |x|^t d\mu^{(\ell)}(x) = \left(  \int_{-1}^1|x|^t\,d\mu^{(1)}(x)\right)^\ell.
  \]

Combining this with~\eqref{eq:UkellGellGk}, it suffices to show that, for every $t > 1$,
  \[
  \int_{-1}^1|x|^t\,d\mu^{(1)}(x) = m(t).
  \]
 Symmetry and the substitution $y=x^2$ give
\begin{align*}
\int_{-1}^1|x|^t\,d\mu^{(1)}(x)
& =\frac{4}{\pi}\int_0^1 x^t\sqrt{1-x^2}\,dx =\frac{2}{\pi}\int_0^1
  y^{(t+1)/2-1}(1-y)^{3/2-1}\,dy
 =\frac{2}{\pi}B\!\left(\frac{t+1}{2},\frac32\right),
\end{align*}
where $B(a, b)$ is the beta function which, for $a, b > 0$, satisfies the identity
\[
B(a,b)=\frac{\Gamma(a)\Gamma(b)}{\Gamma(a+b)}.
\]
Since $\Gamma(3/2)=\frac12\Gamma(1/2)=\frac{\sqrt{\pi}}2$, we conclude that indeed
\[
\int_{-1}^1|x|^t\,d\mu^{(1)}(x)
=\frac{2}{\pi}
 \frac{\Gamma((t+1)/2)\Gamma(3/2)}
      {\Gamma((t+4)/2)}
=m(t).
\]
This completes the proof of the lemma.
\end{proof}

We next obtain the following quick consequence.
\begin{lemma} \label{le:U1h-1Bound2}
Define $\widetilde{U}_h$ as in the following table.
\[
\begin{array}{c|c|c|c|c|c}
	h&4&5&6&7&\geq 8\\ \hline
	\widetilde{U}_h &0.88422&0.79552&0.70618&0.62123&0.54247
\end{array}
\]
Then, for every integer $h \geq 4$, we have
\[
2^h U_{1, h-1} \leq \widetilde{U}_h.
\]
\end{lemma}

\begin{proof}
We apply Lemma~\ref{le:U1h-1Bound1}. From it we obtain the inequalities 
\[
2^h U_{1, h-1} \leq 
\begin{cases}
	2^h \widetilde{U}_{1, h-1}(h) &\text{if $4 \leq h \leq 6,$} \\
	2^7 \widetilde{U}_{1, 6}(8) &\text{if $h =7,$} \\
	2^8 \widetilde{U}_{1, 7}(9) &\text{if $h =8.$} \\
\end{cases}
\] 
Evaluating the expressions on the right hand side numerically yields the claim for $h \leq 8$. Furthermore, for any integer $h \geq 9$, we have
\[
2^h \widetilde{U}_{1,h-1}(9) = 2^8 \widetilde{U}_{1,8-1}(9)  \cdot \left(2 m(9/8)^{8/9}\right)^{h-8} \leq 2^8 \widetilde{U}_{1,7}(9),
\]
and the claim follows from the above numerical computation.
\end{proof}

\section{Lower bounding $H_1(X)$} \label{sec:H1low}
By the definition of $H_1(X)$ we have
\[
H_1(X) \geq \sum_{\substack{p_1 > p_2 > X^\gamma \\ (\frac{\log p_1}{\log X}) \in G_2(\gamma)}} \psi\!\left(\frac{p_1 p_2}{X}\right) |\mathrm{Kl}(1, p_1 p_2)| + \sum_{\substack{p_1 > p_2 > p_3 > X^\gamma \\ (\frac{\log p_1}{\log X}, \frac{\log p_2}{\log X}) \in G_3(\gamma)}} \psi\!\left(\frac{p_1 p_2 p_3}{X}\right) |\mathrm{Kl}(1, p_1 p_2p_3)|.
 \]
By~\eqref{eq:LowUpSump1pr} and~\eqref{eq:primesum->Jh}, we obtain
\begin{equation} \label{eq:Sigma1low}
H_1(X) \geq \left(4 L_{1, 1}  J_2(G_2(\gamma)) + 8 L_{1, 2} J_3(G_3(\gamma))+O(\xi)+o(1)\right) \mathcal{M}_X,
 \end{equation}
where, by numerical computation,
\begin{align*}
 J_2(G_2(\gamma))&= \int_{3/7+\delta}^{1/2}\frac{d\alpha}{\alpha(1-\alpha)}
      =\log\frac{4-7\delta}{3+7\delta} \geq 0.28768,\\
J_3(G_3(\gamma)) &\geq 0.81698.
\end{align*}
Inserting these and the lower bounds from~\eqref{eq:Llower} into~\eqref{eq:Sigma1low} and taking $\xi$ to be sufficiently small, we obtain
\begin{align*}
H_1(X)
&\ge \bigl(0.36031+o(1)\bigr) \widehat\psi(0)\frac{X}{\log X}.
\end{align*}
This proves Proposition \ref{prop:H1(X)-lowerbound}.

\section{Upper bounding $H_2(X)$} \label{sec:H2up}
\subsection{Decomposing $H_2(X)$}
Set
\[
 E_1(n):=\widetilde W_1(n)-\mathbf1_{(n,P(w,z))=1},\qquad
 E_2(n):=\widetilde W_2(n)-\mathbf1_{(n,P(w))=1}.
\]
Both functions are nonnegative. Hence
\begin{align*}
 |W(n)-\widetilde W_1(n)\widetilde W_2(n)| &= \widetilde W_1(n)\widetilde W_2(n) - W(n) \\
&=\widetilde W_1(n) (E_2(n)+\mathbf{1}_{(n, P(w))=1}) -(\mathbf1_{(n,P(z))=1}-\mathbf1_{(n,P(z))=1}\mathbf1_{\Omega(n)>3}) \\
 &=\widetilde{W}_1(n)E_2(n) 
       +\mathbf1_{(n,P(w))=1}E_1(n)+\mathbf1_{(n,P(z))=1}\mathbf1_{\Omega(n)>3}\\
       &\leq \tau(n)E_2(n) 
       +\mathbf1_{(n,P(w))=1}E_1(n)+\mathbf1_{(n,P(z))=1}\mathbf1_{\Omega(n)>3}.
\end{align*}
Thus 
\begin{align*}
|H_2(X)|
&\leq \sum_n \psi\!\left(\frac{n}{X}\right)\mu^2(n)|\mathrm{Kl}(1,n)|
  \Bigg[\mathbf 1_{(n,P(z))=1}\mathbf 1_{\Omega(n)>3} +\mathbf1_{(n,P(w))=1}E_1(n) + \tau(n) E_2(n)  \Bigg] \\
&=:H_{2,1}(X)+H_{2,2}(X)+H_{2, 3}(X),
\end{align*}
say. In the following subsections we shall give upper bounds for $H_{2, j}(X)$.

\subsection{Upper bounding $H_{2,1}(X)$}
Consider $n$ counted by $H_{2, 1}(X)$. Since $8\gamma>1$, we have $\Omega(n) \in \{4, 5, 6, 7\}$. Thus
\begin{align*}
  H_{2, 1}(X) &\leq \sum_{4 \leq r \leq 7} \sum_{\substack{p_1, \dotsc, p_r \\ (\frac{\log p_1}{\log X}, \dotsc, \frac{\log p_{r-1}}{\log X}) \in A_r(\gamma)}} \psi\!\left(\frac{p_1 \cdots p_r}{X}\right) |\mathrm{Kl}(1,p_1 \dotsm p_r)| + o(\mathcal{M}_X) \\
  &=: \sum_{4 \leq r \leq 7}  H_{2, 1, r}(X) + o(\mathcal{M}_X),
\end{align*}
say.

Consider first the case $r\in\{5,6,7\}$. In this case $\kappa_1\le1-(r-1)\gamma\le7/15<1/2$, and thus, by Remark~\ref{rem:WhenAlwaysGood}, $G_r(\gamma) = A_r(\gamma).$ Hence, by~\eqref{eq:LowUpSump1pr}, ~\eqref{eq:primesum->Jh} and Lemma~\ref{le:U1h-1Bound2}, we have, for $r \in \{5, 6, 7\}$,
\begin{equation} \label{eq:H21rup}
  H_{2, 1, r}(X) \leq (1+o(1)+O(\xi)) \widetilde{U}_{r} J_r(A_r(\gamma)) \widehat\psi(0)\frac{X}{\log X}.
\end{equation}
Numerical calculation gives
\[
\begin{array}{c|c|c|c|c}
 h&4&5&6&7 \\ \hline
 J_h(A_h(2/15))\leq & 0.23349 &0.01592 &0.00019 &0.00001
\end{array}
\]
Inserting this and the numerical values from Lemma~\ref{le:U1h-1Bound2} into~\eqref{eq:H21rup} and taking $\xi$ sufficiently small gives
\begin{equation} \label{eq:H21r57}
  \sum_{5 \leq r \leq 7} H_{2, 1, r}(X) \leq (0.01281+o(1))\mathcal M_X.
\end{equation}

Consider then the case $r=4$. In this case we split $A_4(\gamma)$ into $G_4(\gamma)$ and $B_4(\gamma)$. By numerical computation, we have $J_4(B_4(\gamma))<0.00025$.

Thus, by~\eqref{eq:LowUpSump1pr},~\eqref{eq:UpSump1prWeil+},~\eqref{eq:primesum->Jh} and Lemma~\ref{le:U1h-1Bound2}, taking $\xi$ sufficiently small,
\begin{align} \label{eq:H21r4} \begin{aligned}
  H_{2, 1, 4}(X) &\leq \left(\widetilde{U}_{4} J_4(G_4(\gamma))+2\left(\frac{8}{3\pi}\right)^3 J_{4}(B_4(\gamma))+O(\xi)+o(1)\right)\mathcal{M}_X \\
 &= \left(\widetilde{U}_{4} J_4(A_4(\gamma))+\left(2\left(\frac{8}{3\pi}\right)^3-\widetilde{U}_{4}\right) J_{4}(B_4(\gamma))+O(\xi)+o(1)\right)\mathcal{M}_X \\
 &\leq (0.20655+o(1)) \widehat\psi(0)\frac{X}{\log X}.
\end{aligned}
\end{align}
Combining~\eqref{eq:H21r57} and \eqref{eq:H21r4} we obtain
\begin{equation}\label{eq:sigma21gamma}
H_{2,1}(X) =  \sum_{4 \leq r \leq 7}  H_{2, 1, r}(X) + o(\mathcal{M}_X) \leq (0.21936+o(1))\mathcal M_X.
\end{equation}

\subsection{Upper bounding $H_{2,2}(X)$}
For square-free $n$ on the support of $\psi(n/X)$, the identity~\eqref{eq:betasievrem} gives
\[
H_{2, 2}(X) = \sum_{\substack{r \geq 1 \\ r \text{ odd}}}
 \sum_n \psi\!\left(\frac{n}{X}\right)\mu^2(n)|\mathrm{Kl}(1,n)|
 \sum_{\substack{n=p_1\cdots p_r\ell\\
 w \leq p_r<\cdots<p_1<z\\
 p_1\cdots p_m p_m^{2}<X^{\theta},\ m<r,\ m\equiv 1\ (2)\\
 p_1\cdots p_r p_r^{2}\geq X^{\theta}\\
 (\ell,P(p_r))=1}}1.
\]
Note that since $w = X^{1/2^R}$, we can restrict the sum to $r \leq \Omega(n) \leq 2^R$. Also we can restrict to $r \geq 3$ since $3\gamma \leq 1/2-2\sqrt{\delta} = \theta$. 

For $r \geq 3$, we split the $S_r$ contributions according to $h=\Omega(n)$. Note that always $h \in [r+1, 2^R]$. We decompose $\ell = q_1 \dotsm q_{h-r}$ with primes $q_1 > q_2 > \dotsc > q_{h-r} > p_r$. Thus
\[
  H_{2, 2}(X) = \sum_{\substack{3 \leq r \leq 2^R \\ r \text{ odd}}} \sum_{r+1 \leq h \leq 2^R} S_{r, h}(X),
\]
where
\begin{align*}
  S_{r, h}(X) &:= \sum_n \psi\!\left(\frac{n}{X}\right)\mu^2(n)|\mathrm{Kl}(1,n)| \rho_{r, h}(n), \\
\rho_{r, h}(n) &:= \sum_{\substack{n=p_1\cdots p_rq_1 \dotsm q_{h-r}\\
 w \leq p_r<\cdots<p_1<z\\ q_1 > q_2 > \dotsc > q_{h-r} > p_r \\
 p_1\cdots p_m p_m^{2}<X^{\theta},\ m<r,\ m\equiv 1\ (2)\\
 p_1\cdots p_r p_r^{2}\geq X^{\theta}}}1.
\end{align*}
We define also the counterpart of $S_{r, h}(X)$ without the Kloosterman sum via
\[
 T_{r,h}(X)=\sum_n\psi\!\left(\frac{n}{X}\right)\mu^2(n)\rho_{r,h}(n).
\]

Note that $\log n= \log X + O(1)$ on the support of $\psi$. Write $\alpha_j=\log p_j/\log X$ and $\eta_j=\log q_j/\log X$, so that
\begin{equation} \label{eq:etah-r}
\eta_{h-r}=1-\sum_{1 \leq j \leq r} \alpha_j -\sum_{1 \leq j<h-r}\eta_j + O(1/\log X).
\end{equation}

For $h \geq r+2$, define the set of those $(\alpha_1,\ldots,\alpha_r,
\eta_1,\ldots,\eta_{h-r-1})$ that appear in the sums $S_{r, h}(X)$ and $T_{r, h}(X)$ by
\begin{align*}
 A_{r,h}:=\Bigl\{(&\alpha_1,\ldots,\alpha_r,
                      \eta_1,\ldots,\eta_{h-r-1}):
 \delta<\alpha_r<\cdots<\alpha_1\le\gamma,\\
 &\eta_1>\eta_2>\cdots>\eta_{h-r-1}>1-(\alpha_1+\cdots+\alpha_r+\eta_1+\cdots+\eta_{h-r-1})> \alpha_r,\\
 &\alpha_1+\cdots+\alpha_m+2\alpha_m<\theta
       \quad \text{for all odd $m<r$},\\
 &\alpha_1+\cdots+\alpha_r+2\alpha_r\ge\theta\Bigr\}
\end{align*}
and, for $h = r+1$, define it by
\begin{align*}
	A_{r,r+1}:=\Bigl\{(&\alpha_1,\ldots,\alpha_r):
	\delta<\alpha_r<\cdots<\alpha_1\le\gamma,\\
	&1-(\alpha_1+\cdots+\alpha_r)> \alpha_r,\\
	&\alpha_1+\cdots+\alpha_m+2\alpha_m<\theta
	\quad \text{for all odd $m<r$},\\
	&\alpha_1+\cdots+\alpha_r+2\alpha_r\ge\theta\Bigr\}.
\end{align*}
These definitions actually do not quite cover all the possible values of $(\alpha_1,\ldots,\alpha_r,
\eta_1,\ldots,\eta_{h-r-1})$ as we have ignored the error term in the expression~\eqref{eq:etah-r} for $\eta_{h-r}$. However, by Weil's bound, this change only adds an error of size $o(\mathcal{M}_X)$ into $S_{r, H}(X)$ and $T_{r, h}(X)$.

We split $A_{r, h}$ into two regions according to whether we can use~\eqref{eq:LowUpSump1pr} or not. In the latter case we will use~\eqref{eq:UpSump1prWeil+}. Thus we write
\begin{align*}
G_{r, h} &:= \{(\kappa_1, \dotsc, \kappa_{h-1}) \in A_{r,h} \colon 3 \kappa_{r+1} + 2 \kappa_r <2-\delta\}, \\
B_{r, h} &:= A_{r, h} \setminus G_{r, h},
\end{align*}
with $\kappa_h = 1-\kappa_1 - \dotsm - \kappa_{h-1}$.

Note that, for $(\kappa_1, \dotsc, \kappa_{h-1}) \in A_{r,h}$ we have 
\[
\min_{1 \leq j \leq h} \kappa_j = \kappa_r, \quad \max_{1 \leq j \leq h} \kappa_j = \max\{\kappa_1, \kappa_{r+1}\}
\]
and $3 \kappa_1 + 2\kappa_r < 5 \cdot \frac{2}{15} < 2-\delta$, so actually
\[
G_{r, h} = \{(\kappa_1, \dotsc, \kappa_{h-1}) \in A_{r,h} \colon 3 \max_{1 \leq j \leq h} \kappa_{j} + 2 \min_{1 \leq j \leq h} \kappa_j <2-\delta\}.
\]

The prime number theorem,
\eqref{eq:LowUpSump1pr},~\eqref{eq:UpSump1prWeil+},~\eqref{eq:primesum->Jh} and Lemma~\ref{le:U1h-1Bound2} yield, for fixed $R$, that
\begin{align} 
 \frac{T_{r,h}(X)}{\mathcal M_X}
     &=J_h(A_{r,h})+o(1),\label{eq:Trhasymp}
\end{align}
and
\begin{align}\label{eq:Srhup}
\begin{aligned}
 \frac{S_{r,h}(X)}{\mathcal M_X}
     &\leq \widetilde{U}_{h}J_h(G_{r,h})
                +2\left(\frac{8}{3\pi}\right)^{h-1} J_h(B_{r,h})+O(\xi)+o(1) \\
    &=\widetilde{U}_{h}J_h(A_{r,h})
    +\left(2\left(\frac{8}{3\pi}\right)^{h-1}-\widetilde{U}_{h}\right) J_h(B_{r,h})+O(\xi)+o(1). 
\end{aligned}
\end{align}

\begin{lemma} \phantomsection \label{le:hgeq8good}
\begin{enumerate}[(i)]
\item	We have $B_{3,4} = A_{3,4}$.
\item Let $r \geq 3$ be an odd integer and let $h \geq r+1$ be an integer. Assume that $R \geq 20$ and that at least one of the following holds:
\begin{enumerate}[(a)]
	\item $r \geq 7;$
	\item $r = 3$ and $h \geq 6;$
	\item $r = 5$ and $h \geq 7.$
\end{enumerate}
Then $G_{r, h} = A_{r, h}$.
\end{enumerate}
\end{lemma}

\begin{proof}
\textbf{Proof of (i).}
Trivially $B_{3, 4} \subseteq A_{3, 4},$ thus it suffices to show that $A_{3, 4} \subseteq B_{3, 4}$.  Let  $(\alpha_1,\alpha_2,\alpha_3) \in A_{3, 4}$ and write 
\[
\eta_1 = 1-(\alpha_1+\alpha_2+\alpha_3).
\]
It suffices to establish that $3\eta_1+2\alpha_3 \geq 2-\delta$. But this is equivalent to
\[
3\alpha_1+3\alpha_2 +\alpha_3 \leq 1 +\delta,
\]
which is immediate from $\alpha_j \leq 2/15$.

\textbf{Proof of (ii).}
Trivially $G_{r, h} \subseteq A_{r, h},$ thus it suffices to show that $A_{r, h} \subseteq G_{r, h}$. Note that 
\[
\theta = \frac{1}{2}-2\sqrt{\delta} \in \left[\frac{1}{2}-\frac{1}{2^{9}}, \frac{1}{2}\right].
\]

 Let  $(\alpha_1,\ldots,\alpha_r, \eta_1,\ldots,\eta_{h-r-1}) \in A_{r, h}$ and write 
\[
\eta_{h-r} = 1-\sum_{1 \leq j \leq r} \alpha_j - \sum_{1 \leq j \leq h-r-1} \eta_j.
\]
It suffices to establish that $3\eta_1+2\alpha_r <2-\delta$.

Now, by the definition of $A_{r, h}$,
\[
\alpha_1+\cdots+\alpha_r + 2 \alpha_r \geq \theta \quad \text{and}\quad \alpha_r \leq\frac{\alpha_1+\cdots+\alpha_r + 2 \alpha_r}{r+2}.
\]

Consider first the case (a) holds, i.e. $r \geq 7$. Since  $\eta_1 \leq 1-(\alpha_1+\dotsc+\alpha_r)$,
\begin{align*}
	3\eta_1+2\alpha_r &\leq 3-3(\alpha_1+\dotsc+\alpha_r)+2\alpha_r = 3-3\left(\alpha_1+\cdots+\alpha_r + 2 \alpha_r\right) +\left(3\cdot 2+2\right) \alpha_r \\
	&\leq 3-\left(3-\frac{8}{r+2}\right)\theta.
\end{align*}
We see that, for $r \geq 7$, this is $<2-\delta$.

Consider now the case $r \in \{3, 5\}$. We have
\[
\eta_1 \leq 1-(\alpha_1+\dotsc+\alpha_r)-(\eta_2+\dotsb+\eta_{h-r}) \leq 1-(\alpha_1+\dotsc+\alpha_r)-(h-r-1)\alpha_r,
\]
and thus 
\begin{align*}
	3\eta_1+2\alpha_r &\leq 3-3(\alpha_1+\dotsc+\alpha_r)-3(h-r-1)\alpha_r+2\alpha_r \\ 
	&= 3-3\left(\alpha_1+\cdots+\alpha_r + 2 \alpha_r\right) + (8-3(h-r-1))\alpha_r.
\end{align*}
For $r = 3$ and $h\geq 6$, this is 
\begin{align*}
	&\leq 3-\left(3-\frac{2}{5}\right)\theta < 2-\delta.
\end{align*}
For $r = 5$ and $h \geq 7$, this is
\begin{align*}
	&\leq 3-\left(3-\frac{5}{7}\right)\theta < 2-\delta,
\end{align*}
and the claim follows.
\end{proof}

By~\eqref{eq:Srhup} and Lemma~\ref{le:hgeq8good},
\begin{align*}
H_{2, 2}(X) &= \sum_{\substack{3 \leq r \leq 2^R \\ r \text{ odd}}} \sum_{r+1 \leq h \leq 2^R} S_{r, h}(X) \\
&\leq \mathcal{M}_X \sum_{r \in \{3, 5\}} \sum_{r+1 \leq h \leq 6} \left(2\left(\frac{8}{3\pi}\right)^{h-1}-\widetilde{U}_h\right) J_h(B_{r,h})  \\
  & \qquad + \mathcal{M}_X\sum_{\substack{r \in \{3, 5\}}} \sum_{r+1 \leq h \leq 7} \widetilde{U}_{h} J_h(A_{r,h}) + \mathcal{M}_X \sum_{\substack{3 \leq r \leq 2^R \\ \text{$r$ odd}}} \sum_{\substack{r+1 \leq h \leq 2^R \\ h \geq 8}}  \widetilde{U}_{8}J_h(A_{r,h}) + O(\xi\mathcal{M}_X)+ o(\mathcal{M}_X).
\end{align*}

Rearranging, we see that
  \begin{align*}
    H_{2, 2}(X)
    &\leq \mathcal{M}_X \sum_{r \in \{3, 5\}} \sum_{r+1 \leq h \leq 6} \left(2\left(\frac{8}{3\pi}\right)^{h-1}-\widetilde{U}_{h}\right) J_h(B_{r,h}) \\
    &\quad + \mathcal{M}_X \sum_{r \in \{3, 5\}} \sum_{r+1 \leq h \leq 7} \left(\widetilde{U}_{h}-\widetilde{U}_{8}\right) J_{h}(A_{r,h}) \\
&\quad +  \mathcal{M}_X \cdot \widetilde{U}_{8} \sum_{\substack{3 \leq r \leq 2^R \\ \text{$r$ odd}}}  \sum_{r+1 \leq h \leq 2^R} J_{h}(A_{r,h}) + O(\xi\mathcal{M}_X)+ o(\mathcal{M}_X) \\
    &=: H_{2, 2, 1}(X)+H_{2, 2, 2}(X)+H_{2, 2, 3}(X)+O(\xi\mathcal{M}_X)+ o(\mathcal{M}_X),
  \end{align*}
  say.

\subsubsection{Upper bounding $H_{2, 2, 3}(X)$}
Notice first that, by~\eqref{eq:Trhasymp} and~\eqref{eq:betasievrem}, we have
\begin{align} \label{eq:JtoE1} \begin{aligned}
 \mathcal{M}_X \sum_{\substack{3 \leq r \leq 2^R \\ \text{$r$ odd}}}  \sum_{r+1 \leq h \leq 2^R} J_{h}(A_{r,h}) &= \sum_{\substack{3 \leq r \leq 2^R \\ \text{$r$ odd}}}  \sum_{r+1 \leq h \leq 2^R} T_{r, h}(X) + o(\mathcal{M}_X) \\
 &=  \sum_n\psi\left(\frac{n}{X}\right)\mu^2(n) \mathbf{1}_{(n, P(w)) = 1} E_1(n) + o(\mathcal{M}_X),
\end{aligned}
\end{align}
where
\[
E_1(n) = \sum_{d \mid (n, P(w, z))} \lambda_d^+-\mathbf1_{(n,P(w,z))=1}.
\]
Writing
\[
 \mathcal E(n):=\sum_{d\mid(n,P(z))}\lambda_d^+
                         -\mathbf1_{(n,P(z))=1}\geq0,
\]
we have
\begin{equation} \label{eq:E1<=E}
\mathbf{1}_{(n, P(w)) = 1} E_1(n) = \mathbf{1}_{(n, P(w)) = 1} \mathcal{E}(n) \leq \mathcal{E}(n).
\end{equation}

By the linear sieve and asymptotics for rough numbers,
\begin{equation} \label{eq:linsieveminusrough}
\sum_n\psi\left(\frac{n}{X}\right) \mathcal E(n) \leq \mathcal{M}_X \left((\log X)F(\theta/\gamma) \prod_{p < z} (1-1/p)
                         -\frac{\omega_B(1/\gamma)}{\gamma}\right) + o(\mathcal{M}_X),
                     \end{equation}
                     where $\omega_B(u)$ is the Buchstab function (see \cite[(12.19)]{FI10}) and $F$ is the upper linear sieve
function which, for $s \in [3, 5]$ equals
\[
 F(s)=\frac{2e^{\gamma_E}}s
       \left(1+\int_2^{s-1}\frac{\log(v-1)}v\,dv\right),
 \]
 where $\gamma_E$ is the Euler–Mascheroni constant. 
By~\eqref{eq:JtoE1},~\eqref{eq:E1<=E},~\eqref{eq:linsieveminusrough} and Mertens' formula, we obtain
\[
H_{2,2,3}(X) \leq \widetilde{U}_8 \mathcal{M}_X \left(\frac{e^{-\gamma_E}}{\gamma} F(\theta/\gamma)
-\frac{\omega_B(1/\gamma)}{\gamma}\right) + o(\mathcal{M}_X).
\]
Numerical computation yields, once $R$ is sufficiently large,
\[
H_{2,2,3}(X) \leq (0.08669+o(1)) \mathcal{M}_X.
\]

\subsubsection{Upper bounding $H_{2,2,1}(X)$ and $H_{2,2,2}(X)$} 
It remains to study the contribution of $r \in \{3, 5\}$ and $r+1 \leq h \leq 7$. Numerical computation gives, once $\delta$ is sufficiently small, 
\[
\begin{array}{c|c|c}
 r & h & J_h(A_{r,h}) \leq \\ \hline
 3 & 4 & 0.01374 \\
 3 & 5 & 0.02378 \\
 3 & 6 & 0.01196 \\
 3 & 7 & 0.00202  \\
 5 & 6 & 0.00846  \\
 5 & 7 & 0.01928 
\end{array}
\]
and $J_6(B_{5,6}) \leq 0.00003$. Furthermore, by Lemma~\ref{le:hgeq8good}, $B_{3, 4}=A_{3,4}$ and $J_h(B_{r,h}) = 0$ for $(r,h) \in \{(3,6), (3,7), (5, 7)\}.$ The proof of Lemma~\ref{le:hgeq8good} shows that $J_{5}(B_{3, 5})$ shrinks with $\delta$ and so, once $R$ is sufficiently large but fixed, $J_{5}(B_{3, 5}) \leq 0.00001$.

\subsubsection{Combining the contributions of $H_{2, 2, j}(X)$}
Combining everything and taking $\xi$ sufficiently small, we obtain
\begin{equation}\label{eq:sigma22cert78}
 \frac{H_{2,2}(X)}{\mathcal M_X}
 \leq0.10709+o_\delta(1).
\end{equation}

\subsection{Upper bounding $H_{2,3}(X)$}
The Weil bound gives
\[
 H_{2,3}(X)\leq\sum_n\psi(n/X)\mu^2(n)\tau(n)^2E_2(n).
\]
Now we apply a consequence of the definition of $\beta$-sieve coefficients (see~\cite[Lemma 3.2(i)]{MM23} with $A = 1$ --- note that part (i) works for our choice $\beta_0 = 100$ once $R$ is sufficiently large).
Writing
\[
  z_j = X^{\delta (\beta_0-1)^j/\beta_0^j},
\]
it gives
\[
 E_2(n)\ll\sum_{j\geq\delta^{-1/2}-\beta_0}
                2^{-j}\mathbf1_{(n,P(z_j))=1}\tau(n)^2.
\]
Since $\mu^2(n)\tau(n)^4=\mu^2(n)16^{\Omega(n)}$, Shiu's bound (see \cite{Sh80}) yields
\[
\sum_{j\geq\delta^{-1/2}-\beta_0} 2^{-j} \sum_n\psi(n/X)\mu^2(n)\tau(n)^4\mathbf1_{(n,P(z_j))=1}
 \ll \frac X{\log X}\sum_{j\geq\delta^{-1/2}-\beta_0}
                   \frac{1}{2^j}\left(\frac{\log X}{\log z_j}\right)^{16}.
\]
Recall $\beta_0 = 100$, so that
\[
\frac{1}{2^j}\left(\frac{\log X}{\log z_j}\right)^{16} = \delta^{-16} \left(\frac{(100/99)^{16}}{2}\right)^j < \delta^{-16} (2/3)^j.
\]
Consequently
\begin{equation}\label{eq:sigma23cert78}
 \frac{H_{2,3}(X)}{\mathcal M_X}
 \ll \delta^{-16}
       \sum_{j\geq\delta^{-1/2}-100}(2/3)^j \ll
       \delta^{-16}(2/3)^{\delta^{-1/2}-100}.
\end{equation}
Thus, once $\delta$ is sufficiently small, 
\[
H_{2,3}(X) \leq 0.00001 \mathcal M_X.
\]

\subsection{Final bound for $H_2(X)$}
Combining the above, we obtain, once $R$ is sufficiently large but fixed,
\begin{align*}
 \frac{|H_2(X)|}{\mathcal M_X}&\leq0.21936+0.10709+0.00001+o(1) = 0.32646+o(1),
\end{align*}
and Proposition~\ref{prop:H2(X)-upperbound} follows.

\bibliographystyle{plain}

\end{document}